\documentclass[12pt,reqno]{amsart}

\usepackage{amsmath,amssymb,amsthm,mathtools}
\usepackage{mathrsfs}
\usepackage{enumitem}
\usepackage{microtype}
\usepackage[colorlinks=true,allcolors=blue,hypertexnames=false]{hyperref}
\usepackage{comment}
\usepackage{tikz}

\numberwithin{equation}{section}

\newtheorem{theorem}{Theorem}[section]
\newtheorem{proposition}[theorem]{Proposition}
\newtheorem{lemma}[theorem]{Lemma}
\newtheorem{corollary}[theorem]{Corollary}
\newtheorem{conjecture}[theorem]{Conjecture}
\theoremstyle{definition}
\newtheorem{remark}[theorem]{Remark}

\newcommand{\R}{\mathbb R}
\newcommand{\Rn}{\mathbb R^n}
\newcommand{\Sn}{S^{n-1}}

\newcommand{\Kn}{\mathcal K^n}
\newcommand{\Koo}{\mathcal K_o^n}
\newcommand{\KG}{\mathcal K_G}
\newcommand{\dd}{\,d}

\DeclareMathOperator{\supp}{supp}
\DeclareMathOperator{\tr}{tr}
\DeclareMathOperator{\Var}{Var}

\makeatletter
\@namedef{subjclassname@2020}{2020 Mathematics Subject Classification}
\renewcommand{\keywordsname}{Keywords}
\def\@setsubjclass{%
  {\itshape\subjclassname:}\enspace\@subjclass\@addpunct.}
\def\@setkeywords{%
  {\itshape\keywordsname:}\enspace\@keywords\@addpunct.}
\makeatother

\title[Irreducibility in the $L_p$ Minkowski problem]
{Irreducibility in the $L_p$ Minkowski problem}
\author{Junjie Shan}
\address{School of Mathematics, Sichuan University,
Chengdu, Sichuan, 610064, P. R. China}
\email{shanjjmath@163.com}
\date{}
\hypersetup{
 pdftitle={Irreducibility in the Lp Minkowski problem},
 pdfauthor={Junjie Shan}}

\begin{document}
\begin{abstract}
In this paper, we study the $L_p$ Minkowski problem for
$p<0$ under group actions.
For $n\ge2$, a subgroup $G\le O(n)$ is irreducible if and
only if the $L_p$ Minkowski inequality holds on a nonempty
interval of negative exponents for all $G$-invariant
convex bodies.
This interval can be chosen uniformly over all irreducible
groups in a fixed dimension.
For each irreducible group, the optimal threshold for the
inequality also governs uniqueness for the $L_p$ Minkowski
problem in the $G$-invariant class.
\end{abstract}
\maketitle

\section{Introduction}

The classical Minkowski problem connects local boundary geometry
with the global geometry of convex bodies. It asks for necessary
and sufficient conditions for a finite Borel measure on the unit
sphere $\Sn$ to be the surface area measure of a convex body.
Lutwak \cite{Lutwak} introduced its $L_p$ extension as part of the
$L_p$ Brunn--Minkowski theory.
For a convex body $K$ containing the origin in its interior, the
$L_p$ surface area measure is
\begin{equation}\label{intro:Sp}
	dS_pK=h_K^{1-p}\,dS_K,
\end{equation}
where $h_K$ is the support function and $S_K$ is the surface area
measure. The cases $p=1$ and $p=0$ are the classical and logarithmic
Minkowski problems, respectively. For surveys, see
\cite{BoroczkySurvey,HuangYangZhangSurvey}.

When the prescribed measure has a positive smooth density $f$ on $\Sn$, the $L_p$ Minkowski
problem reduces to the Monge--Amp\`ere equation
\begin{equation}\label{intro:MA}
	h^{1-p}\det(\nabla_S^2h+hI)=f
	\qquad\text{on }\Sn,
\end{equation}
where $h>0$ is the unknown support function and $\nabla_S^2h$ is its
covariant Hessian on $\Sn$.

The existence part of the even $L_p$ Minkowski problem was solved
by Lutwak \cite{Lutwak} for $p>1$, and by Haberl,
Lutwak, Yang and Zhang \cite{HaberlLutwakYangZhang} for $0<p<1$.
At $p=0$, B\"or\"oczky, Lutwak, Yang and Zhang \cite{BLYZLogM}
characterized the even data admitting an origin-symmetric solution
by the subspace concentration condition.
For further results, see
\cite{BianchiBoroczkyColesantiSmooth,BoroczkyHenk,ChengYau,Firey,
	HenkLinke,LutwakOliker,LutwakYangZhangMinkowski}.

The $L_p$ Minkowski problem for $p<0$ is a longstanding open
problem. This range includes the centro-affine
Minkowski problem at $p=-n$.
Existence results for absolutely continuous data were obtained
for $-n<p<0$ in \cite{BianchiBoroczkyColesantiYang,ChouWang},
and for positive smooth densities when $p<-n$ in
\cite{GuangLiWang,GuangLiWangSupercritical}. In the discrete case, Zhu \cite{ZhuCentroAffine,ZhuNegative}
proved existence for every $p<0$ under geometric conditions
on the support.
The author \cite{ShanDiscrete} obtained a homological sufficient
condition depending only on the support. The more general dual curvature density equation was studied
under group symmetry in \cite{BoroczkyKovacsMuiZhang}.

Uniqueness is closely related to the $L_p$ Minkowski inequality.
Solutions to the classical Minkowski problem are unique up to
translation; for $p>1$, the
$L_p$ Minkowski inequality yields uniqueness, up to dilation when
$p=n$ \cite{Lutwak,Schneider}.
For $0<p<1$, uniqueness fails in general \cite{ChenLiZhuMonge}.
In the origin-symmetric class, Kolesnikov and Milman
\cite{KolesnikovMilman} and Chen, Huang, Li and Liu
\cite{ChenHuangLiLiu} established local and global inequalities,
respectively, for $p<1$ sufficiently close to $1$.
Putterman \cite{Putterman} proved the equivalence of the local
and global inequalities for $0\le p<1$. For local inequalities at $p=0$, see
\cite{ColesantiLivshytsMarsiglietti,VanHandel}.
He and Liu \cite{HeLiu} established uniqueness at the optimal
spectral threshold in the smooth origin-symmetric class. 

At $p=0$, B\"or\"oczky, Lutwak, Yang and Zhang
\cite{BLYZLogBM} conjectured the logarithmic Brunn--Minkowski
inequality for origin-symmetric bodies and proved it in the plane. 
Further cases were established under symmetry assumptions
\cite{BoroczkyKalantzopoulos,RotemComplex,Saroglou}.
Recent preprints propose proofs of the inequality for general
origin-symmetric bodies \cite{OpenAILogBM} and for convex bodies
with centroid at the origin \cite{LSX}.

For every $-n<p<0$, Jian, Lu and Wang
\cite{JianLuWangNonuniqueness} constructed smooth even densities
for which the $L_p$ Minkowski problem has multiple
origin-symmetric solutions. Milman \cite{MilmanIsospectral}
related nonuniqueness to the spectrum of the
Hilbert--Brunn--Minkowski operator; see also
\cite{BoroczkySaroglouUniqueness}.
Milman \cite{MilmanCentroAffine} and Ivaki and Milman
\cite{IvakiMilmanPinching} established $L_p$ Minkowski
inequalities and uniqueness in the origin-symmetric class under
curvature pinching, in parameter ranges that include negative
exponents. For related work, see
\cite{AndrewsClassification,DuWangZhu,HeLiWangMultiple,
	LiWanClassification,LiCentroAffineMultiplicity,
	LiLiuLuNonuniqueness,LiuLuIsotropic}.

\begin{comment}
In this paper, we study the $L_p$ Minkowski inequality and
the associated uniqueness problem for $p<0$ under group symmetry.
We prove that the inequality holds on a nonempty interval of
negative exponents for all group-invariant convex bodies
if and only if the group is irreducible.
Moreover, for an irreducible group and $p<0$ sufficiently
close to zero, the $L_p$ Minkowski problem has a unique
invariant solution for every nonzero finite invariant measure.
\end{comment}

In this paper, we study the $L_p$ Minkowski inequality
and the associated uniqueness problem for $p<0$ under
group actions.
We seek algebraic conditions on the group that ensure
the inequality.

Throughout the paper, $n\ge2$. Let $\Kn$ denote the class of convex bodies in $\Rn$, and let
$\Koo$ consist of those containing the origin in their interiors.
Given a subgroup $G$ of the orthogonal group $O(n)$, we write
\[
\KG=\{K\in\Kn:gK=K\text{ for every }g\in G\}
\]
for the class of \textit{$G$-invariant convex bodies}.
A Borel measure $\mu$ on $\Sn$ is \textit{$G$-invariant} if
$\mu(gE)=\mu(E)$ for every $g\in G$ and every Borel set
$E\subset\Sn$. The class $\mathcal K_e^n$ of origin-symmetric
convex bodies is precisely $\mathcal K_{\{\pm I\}}$, where
$I$ is the identity map.

We call $G$ \textit{irreducible} if the only linear subspaces
$L\subset\Rn$ satisfying $gL=L$ for every $g\in G$ are
$\{0\}$ and $\Rn$. The group $\{\pm I\}$ preserves every linear
subspace and is therefore reducible.
In contrast, the rotational symmetry group of an equilateral
triangle, generated by rotation through $2\pi/3$, is irreducible.
If $G$ is irreducible, every $K\in\KG$ has centroid at the origin
and hence belongs to $\Koo$.

For an irreducible group $G\le O(n)$, it may happen that
neither $\KG$ nor $\mathcal K_e^n$ contains the other
(e.g., when $G$ is the symmetry group of a regular simplex),
or that the former is contained in the latter
(e.g., when $G$ is the symmetry group of a cube).
These two possibilities are illustrated as follows:

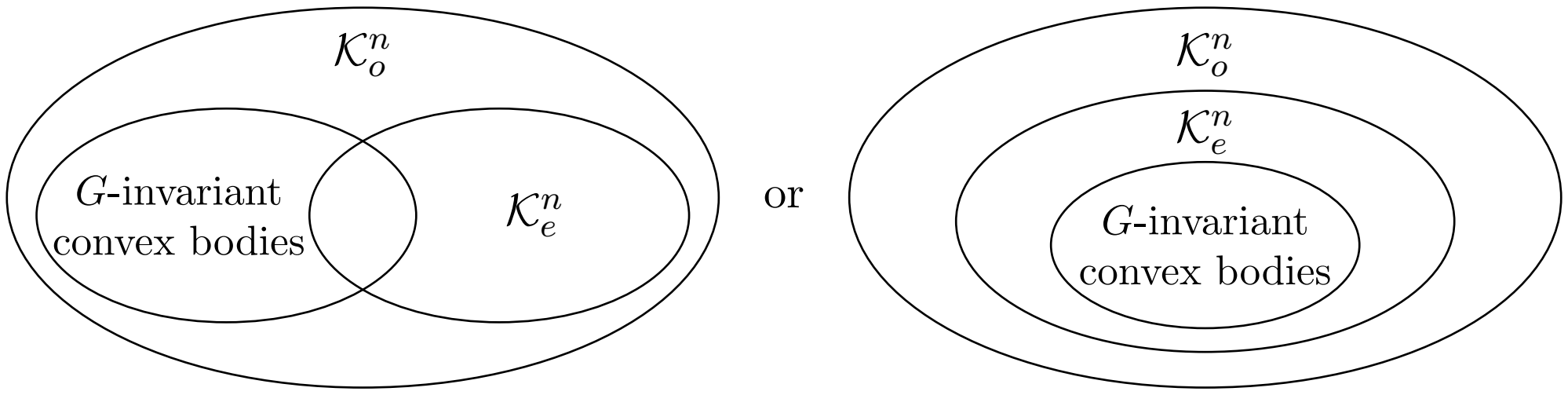
\begin{figure}[ht]
	\centering
	\begin{tikzpicture}[font=\small, line width=0.5pt]
		\begin{scope}
			\draw (0,0) ellipse (3cm and 1.6cm);
			\node at (0,1.2) {$\Koo$};
			
			\draw (-1.15,-0.15) ellipse (1.6cm and 0.9cm);
			\draw (1.15,-0.15) ellipse (1.6cm and 0.9cm);
			
			\node[align=center,font=\footnotesize]
			at (-1.55,-0.15)
			{$G$-invariant\\convex bodies};
			\node at (1.45,-0.15) {$\mathcal K_e^n$};
		\end{scope}
		
		\node at (3.55,0) {or};
		
		\begin{scope}[xshift=7.1cm]
			\draw (0,0) ellipse (3cm and 1.6cm);
			\node at (0,1.2) {$\Koo$};
			
			\draw (0,-0.2) ellipse (2.1cm and 1.1cm);
			\node at (0,0.55) {$\mathcal K_e^n$};
			
			\draw (0,-0.4) ellipse (1.3cm and 0.7cm);
			\node[align=center,font=\footnotesize]
			at (0,-0.4)
			{$G$-invariant\\convex bodies};
		\end{scope}
	\end{tikzpicture}
	\caption{Possible relations between $\KG$ and $\mathcal K_e^n$
		for irreducible groups.}
	\label{fig:invariant-classes}
\end{figure}

An existence theory based on irreducibility was developed
in the author's earlier work \cite{ShanGroup}.
In particular, if $G$ is irreducible, every nonzero
finite $G$-invariant Borel measure on $\Sn$ is the $L_p$ surface
area measure of some $K\in\KG$.
For a broader class of group actions, concentration on invariant
subspaces yields existence criteria for the dual Minkowski
problem \cite{ShanDual}.

\begin{comment}
In this paper, we give a geometric characterization of
irreducibility: the $L_p$ Minkowski inequality holds on a
nonempty  interval of negative exponents for all
$G$-invariant convex bodies if and only if $G$ is irreducible.
On this interval, we establish uniqueness for the $L_p$
Minkowski problem in $\KG$.

For a broader class of group actions, the author \cite{ShanDual}
obtained existence criteria for the dual Minkowski problem in
terms of concentration on invariant subspaces.
We now study uniqueness in $\KG$ through the $L_p$ Minkowski
inequality.
\end{comment}

For $K\in\Koo$, let $V_K$ be its cone-volume measure and
$\bar V_K$ its probability normalization:
\begin{equation}\label{intro:cone-volume}
	dV_K=\frac1n h_K\,dS_K,\qquad
	d\bar V_K=\frac{h_K\,dS_K}{nV(K)},
\end{equation}
where $V(K)$ denotes volume. For $p<0$ and $K,L\in\Koo$, the
$L_p$ Minkowski inequality takes the form
\begin{equation}\label{intro:mixed}
	I_p(K,L):=\int_{\Sn}\left(\frac{h_L}{h_K}\right)^p\,d\bar V_K
	\le\left(\frac{V(L)}{V(K)}\right)^{p/n}.
\end{equation}
On $\Koo$, inequality \eqref{intro:mixed}
for all pairs $K,L$ is equivalent to the $L_p$ Brunn--Minkowski
inequality
\begin{equation}\label{intro:BM}
	V\!\left(\left[((1-t)h_K^p+t h_L^p)^{1/p}\right]\right)^{p/n}
	\le (1-t)V(K)^{p/n}+tV(L)^{p/n},
\end{equation}
for $0<t<1$, where $[\cdot]$ denotes the Wulff shape defined in
\eqref{pre:wulff-body}.

\medskip
\noindent\textbf{Question.}
For which subgroups $G\le O(n)$ does \eqref{intro:mixed}
hold for some $p<0$ and all $G$-invariant $K,L\in\Koo$?
\medskip

For each subgroup $G\le O(n)$, define
\begin{equation}\label{intro:threshold}
	\varepsilon(G)=\sup\bigl\{a>0:
	\eqref{intro:mixed}\text{ holds at }p=-a
	\text{ for all }K,L\in\KG\cap\Koo\bigr\}.
\end{equation}
We set $\varepsilon(G)=0$ if no such $a>0$ exists.
Jensen's inequality shows that if \eqref{intro:mixed} holds
for all $K,L\in\KG\cap\Koo$ at one negative exponent, then it
holds at every larger negative exponent.

\begin{theorem}\label{intro:uniform}
	Let $n\ge2$ and $G\le O(n)$. Then $\varepsilon(G)>0$ if and
	only if $G$ is irreducible.
	If $G$ is irreducible, \eqref{intro:mixed} holds for every
	$-\varepsilon(G)<p<0$ and all $K,L\in\KG$, with equality
	if and only if $K$ and $L$ are positive dilates.
	If $0<\varepsilon(G)<\infty$, the inequality also holds at
	$p=-\varepsilon(G)$.
\end{theorem}

Theorem~\ref{intro:uniform} gives a geometric
characterization of irreducibility.
This is precisely the assumption on $G$ under which
we established existence in \cite{ShanGroup}.

We have $\varepsilon(G)=+\infty$ precisely when the closure
$\overline G$ of $G$ in $O(n)$ acts transitively on $\Sn$:
for any $u,v\in\Sn$, there exists $g\in\overline G$ such that
$gu=v$. In this case, the $G$-invariant convex bodies are
exactly the balls centered at the origin.

For irreducible $G$, the same threshold $-\varepsilon(G)$
governs uniqueness for the $G$-invariant $L_p$ Minkowski problem.
\begin{theorem}\label{tp:threshold}
	Let $G\le O(n)$ be irreducible.
	\begin{enumerate}[label=\textup{(\roman*)},beginpenalty=10000]
		\item For $-\varepsilon(G)<p<0$, every nonzero finite
		$G$-invariant Borel measure $\mu$ on $\Sn$ admits exactly one
		$K\in\KG$ satisfying $S_pK=\mu$.
		\item For every $p<-\varepsilon(G)$, there is a nonzero finite
		$G$-invariant Borel measure $\mu$ on $\Sn$ for which
		$S_pK=\mu$ has at least two distinct solutions in $\KG$.
	\end{enumerate}
\end{theorem}

In the plane, we determine $\varepsilon(G)$ for every subgroup
$G\le O(2)$. For the cyclic group $C_m$ of order $m$ and the
dihedral group $D_m$ of order $2m$,
\begin{equation}\label{intro:plane}
	\varepsilon(C_m)=\varepsilon(D_m)
	=\frac{2\cos(\pi/m)}{1-\cos(\pi/m)},\qquad m\ge3.
\end{equation}
For every irreducible $G\le O(2)$ with finite
$\varepsilon(G)$, the $L_p$ Minkowski problem is uniquely
solvable in $\KG$ at $p=-\varepsilon(G)$; see
Theorem~\ref{tp:planar-threshold}.

The negative interval can be chosen uniformly over all
irreducible groups in a fixed dimension. Set
\begin{equation}\label{intro:delta}
	\delta_n=\inf\{\varepsilon(G):G\le O(n)
	\text{ is irreducible}\}.
\end{equation}
The planar results give $\delta_2=2$.
In every dimension, we obtain the following bounds.

\begin{theorem}\label{intro:dimension-bound}
	For every $n\ge2$,
	\begin{equation}\label{intro:delta-bounds}
		\beta_n\le\delta_n\le2,\qquad \beta_n=(10n)^{-300n}.
	\end{equation}
\end{theorem}

Thus, for every irreducible $G\le O(n)$ and every
$-\beta_n<p<0$, the $L_p$ Minkowski problem is uniquely
solvable in $\KG$.
We conjecture that $\delta_n=2$ for all $n\ge3$.

The main analytic step is a uniform improvement of the
logarithmic spectral bound for the Hilbert--Brunn--Minkowski
operator on $G$-invariant functions.
Combining irreducibility with the calculations in moment
coordinates from \cite{LSX,OpenAILogBM}, we obtain a positive
gap depending only on the dimension.
This estimate leads to the global $L_p$ Minkowski inequality
and its equality cases, which yield uniqueness for the
$L_p$ Minkowski problem in $\KG$.
For irreducible $G$, a variational argument yields two
distinct solutions in $\KG$ for a suitable measure whenever
the inequality fails.

Section~\ref{sec:preliminaries} collects preliminaries.
Sections~\ref{ac:section-variations}--\ref{gg:section-global}
establish the spectral estimates and prove the global
$L_p$ Minkowski inequality.
Section~\ref{tp:sec-threshold} treats the optimal threshold,
uniqueness and nonuniqueness.
The final two sections determine the planar thresholds
and prove the upper bound in every dimension.

\section{Preliminaries}\label{sec:preliminaries}

A convex body is a compact convex subset of $\Rn$ with nonempty
interior. We call it centered if its centroid is the origin.
We denote the Euclidean unit ball by $B^n$ and its volume by $\omega_n$.
The support function of $K\in\Kn$ is
\[
 h_K(u)=\max_{x\in K}\langle x,u\rangle,
 \qquad u\in\Sn.
\]
We use $\langle\cdot,\cdot\rangle$ and $|\cdot|$ for the Euclidean
inner product and norm, and their Hilbert--Schmidt extensions to
matrices and tensors. For a Lebesgue measurable set $E$ in Euclidean space,
$|E|$ denotes its measure and $\mathbf1_E$ its indicator function.
For $s\in\R$, write $s_+=\max\{s,0\}$.
Let $\nu_K$ be the outer unit normal map, defined at
$\mathcal H^{n-1}$-almost every point of $\partial K$, where
$\mathcal H^{n-1}$ denotes $(n-1)$-dimensional Hausdorff measure.
The surface area measure of $K$ is
\[
 S_K(E)=\mathcal H^{n-1}(\nu_K^{-1}(E))
 \qquad\text{for Borel sets }E\subset\Sn.
\]
Hausdorff convergence of convex bodies is equivalent to uniform
convergence of their support functions. Volumes and surface area
measures are continuous under this convergence; see
\cite{Schneider}.

Let $\sigma$ denote spherical Lebesgue measure and let
$\sigma_0=\sigma/(n\omega_n)$ be its normalization to a
probability measure. For a smooth function $h$ on $\Sn$, set
\begin{equation}\label{pre:curvature-matrix}
 Q_h=\nabla_S^2h+hI,
\end{equation}
where $\nabla_S$ is the covariant derivative on the sphere and
$I$ is the identity on the tangent space.
If $h=h_K$ is a support function and $Q_h>0$, then
$dS_K=\det Q_h\,d\sigma$; see \cite[Sections~2.5 and~4.2]{Schneider}.
We call such a body smooth with positive Gauss curvature when
$h\in C^\infty$. The identity
\[
 \int_{\Sn}h_K\,dS_K=nV(K)
\]
shows that $V_K(\Sn)=V(K)$ and that $\bar V_K$ in
\eqref{intro:cone-volume} is a probability measure for $K\in\Koo$.
The scaling laws are
\begin{equation}\label{pre:scaling}
 S_p(tK)=t^{n-p}S_pK,\qquad
 \bar V_{tK}=\bar V_K\qquad(t>0).
\end{equation}
We also use the mixed volume
\[
V_1(K,L)=\frac1n\int_{\Sn}h_L\,dS_K.
\]

For a positive continuous function $q$ on the sphere, its Wulff
shape is
\begin{equation}\label{pre:wulff-body}
 [q]=\bigcap_{u\in\Sn}
       \{x\in\Rn:\langle x,u\rangle\le q(u)\}.
\end{equation}
In particular, $[h_K]=K$ for $K\in\Koo$.
Aleksandrov's variational lemma \cite[Lemma~7.5.3]{Schneider}
shows that if $\psi\in C(\Sn)$ and $q_t(u)$ is positive and jointly
continuous in $(t,u)$, with $q_0=h_K$ and
$q_t=h_K+t\psi+o(|t|)$ uniformly as $t\to0$, then
\begin{equation}\label{pre:wulff-variation}
 \left.\frac d{dt}V([q_t])\right|_{t=0}
 =\int_{\Sn}\psi\,dS_K.
\end{equation}
The support function of the Wulff shape satisfies $h_{[q_t]}\le q_t$. The equivalence of \eqref{intro:mixed} and \eqref{intro:BM}
follows by the same argument as in
\cite[Lemma~3.1]{BLYZLogBM}.

We next record the group-invariance facts used throughout the paper.
Let $G\le O(n)$ be a subgroup. A function $f$ on a $G$-invariant set is
$G$-invariant if $f(gx)=f(x)$ for every $g\in G$.
Let $\overline G$ denote the closure of $G$ in $O(n)$.
By \cite[Lemmas~7.2 and~7.6]{ShanGroup},
$\mathcal K_G=\mathcal K_{\overline G}$, and $G$ and $\overline G$
have the same invariant finite Borel measures on $\Sn$.
The two groups also have the same invariant linear subspaces. Consequently, $\varepsilon(G)=\varepsilon(\overline G)$,
and $G$ is irreducible if and only if $\overline G$ is. We say that $G$ is \emph{transitive} on $\Sn$ if, for every
$u,v\in\Sn$, there exists $g\in G$ such that $gu=v$.

For a compact subgroup $G\le O(n)$, let $\nu_G$ denote its
normalized Haar measure; see \cite[Section~2.2]{Folland}.
For a continuous function $f$ on $\Sn$ or $\Rn$, its group
average is the $G$-invariant function
\begin{equation}\label{pre:group-average}
	x\longmapsto\int_G f(gx)\,d\nu_G(g).
\end{equation}
For a finite group, this is simply
$|G|^{-1}\sum_{g\in G}f(gx)$.
Averaging preserves smoothness and preserves the class of
support functions. 

By \cite[Proposition~3.6]{ShanGroup}, $\KG\subset\Koo$ if and
only if $G$ has no nonzero fixed points.
In particular, $\KG\subset\Koo$ for every irreducible group $G$,
since any nonzero fixed point would span a one-dimensional
$G$-invariant subspace.

The centroid of a $G$-invariant convex body is fixed by $G$.
If $G$ is irreducible, every $K\in\KG$ is centered, and every
nonzero finite $G$-invariant Borel measure $\mu$ on $\Sn$ satisfies
\[
\int_{\Sn}u\,d\mu(u)=0,\qquad
\operatorname{span}(\operatorname{supp}\mu)=\Rn.
\]
The first equality follows from the absence of nonzero fixed
points, and the second from \cite[Corollary~4.2]{ShanGroup}.

\begin{lemma}[{\cite[Proposition~6.1 and Lemma~6.2]{ShanGroup}}]
	\label{gg:compactness}
	Let $n\ge2$, and let $G\le O(n)$ be irreducible.
	For every $K\in\KG$, the John ellipsoid of $K$ is a ball
	$rB^n$ centered at the origin, and
	\begin{equation}\label{pre:john-inclusions}
		rB^n\subset K\subset nrB^n.
	\end{equation}
	If $V(K)=1$, then
	\[
	\frac1{n\omega_n^{1/n}}B^n\subset K
	\subset\frac n{\omega_n^{1/n}}B^n.
	\]
\end{lemma}

For a smooth body $K\in\Koo$ with positive Gauss curvature and a nonzero smooth
function $f\in C^\infty(\Sn)$ satisfying $\int_{\Sn} f h_K\,dS_K=0$,  define the Rayleigh quotient
\begin{equation}\label{pre:rayleigh}
 \mathcal R_K(f)=
 \frac{\displaystyle\int_{\Sn}h_K^2
      \langle Q_{h_K}^{-1}\nabla_Sf,\nabla_Sf\rangle\,dS_K}
      {\displaystyle\int_{\Sn}f^2h_K\,dS_K}.
\end{equation}
For such a $G$-invariant body $K$, the invariant spectral gap is
\begin{equation}\label{pre:invariant-gap}
\lambda_1^G(K)=
 \inf_{\substack{f\in C^\infty(\Sn),\ f\ne0\\
                 f\text{ is }G\text{-invariant}\\
                 \int f h_K\,dS_K=0}}\mathcal R_K(f).
\end{equation}
We set $\lambda_1^G(K)=+\infty$ if no such function exists.
For example, when $G=SO(n)$ with $n\ge2$, every
$G$-invariant function on $\Sn$ is constant, and the condition
$\int_{\Sn}f h_K\,dS_K=0$ forces $f=0$.
The Rayleigh quotient \eqref{pre:rayleigh} is unchanged by a positive dilation of $K$.
The corresponding Hilbert--Brunn--Minkowski operator and its
Dirichlet form are given in
\eqref{gg:linearized-operator}--\eqref{gg:linearized-energy}.

We finish this section with the obstruction to a negative range of 
$p$
for reducible groups.

\begin{proposition}\label{pre:reducible}
	Let $n\ge2$, and let $G\le O(n)$ be reducible.
	Then $\varepsilon(G)=0$.
\end{proposition}

\begin{proof}
	Since $G$ is reducible, we may write $\Rn=E\oplus F$
	as an orthogonal sum of nonzero $G$-invariant subspaces.
	Let $k=\dim E$, and let $B_E$ and $B_F$ be the Euclidean
	unit balls in $E$ and $F$, respectively. Put
	$K=B_E\times B_F$ and $L=aB_E\times bB_F$, where
	$a,b>0$, $a^kb^{n-k}=1$, and $a\ne1$.
	Both $K$ and $L$ are $G$-invariant and have the same volume.
	
	The boundary of $K$ is the union of
	$\partial B_E\times B_F$ and $B_E\times\partial B_F$.
	The areas of these two boundary parts are $kV(K)$ and
	$(n-k)V(K)$, respectively. Their outer unit normals
	lie in $E$ and $F$, respectively, almost everywhere,
	and $h_K=1$ in these directions.
	Thus $\bar V_K(\Sn\cap E)=k/n$ and
	$\bar V_K(\Sn\cap F)=(n-k)/n$.
	The ratio $h_L/h_K$ equals $a$ and $b$ on these two sets,
	respectively. Hence, for every $p<0$,
	\[
	I_p(K,L)=\frac kn a^p+\frac{n-k}{n}b^p
	> (a^kb^{n-k})^{p/n}=1.
	\]
	The strict inequality follows from the weighted
	arithmetic--geometric mean inequality, since $a\ne b$.
	Since $K$ and $L$ have the same volume, this violates
	\eqref{intro:mixed} for every $p<0$.
	Hence $\varepsilon(G)=0$.
\end{proof}

\section{Variations and moment coordinates}\label{ac:section-variations}

We first record the variation formulas and the Neumann estimate used
in Section~\ref{gg:section-gap}. We then establish the moment-coordinate
estimates and the approximation result needed to pass to a convex
body in Section~\ref{ac:section-limit}.

For the first two lemmas, let $K$ be a smooth strictly convex body
with positive Gauss curvature and $0\in\operatorname{int}K$.
The inverse Gauss map $x\colon\Sn\to\partial K$ is given by
\[
 x(u)=h_K(u)u+\nabla_Sh_K(u).
\]
We use $Q_{h_K}$ as defined in \eqref{pre:curvature-matrix}.

For $f\in C^\infty(\Sn)$, let $h_t=h_Ke^{tf}$. For sufficiently small $|t|$,
$h_t$ is the support function of a smooth strictly convex body $K_t$.
The normal velocity at $t=0$ is the function $b$ on $\partial K$ given by
\[
 b(y)=h_K(\nu_K(y))f(\nu_K(y)),\qquad y\in\partial K.
\]

\begin{lemma}\label{ac:weighted-variation}
Let $w$ be a smooth function on a neighborhood of $K$, and put
$J_w(t)=\int_{K_t}w\,\dd x$. Then
\begin{align}
 J_w'(0)&=\int_{\partial K}bw\,\dd\mathcal H^{n-1},\label{ac:first-variation}\\
 J_w''(0)&=\int_{\Sn}\left[
 (nw(x)+\nabla w(x)\cdot x)f^2
 -w(x)h_K\langle Q_{h_K}^{-1}\nabla_Sf,\nabla_Sf\rangle
 \right]h_K\det Q_{h_K}\,\dd\sigma.\label{ac:second-variation}
\end{align}
\end{lemma}

\begin{proof}
	The first variation formula (see, e.g.,
	\cite{KolesnikovMilmanBoundary}) gives
\begin{equation}\label{ac:weighted-first-variation}
	J_w'(t)=\int_{\Sn}w(x_t)h_tf\det Q_{h_t}\,\dd\sigma,
\end{equation}
	where $x_t(u)=h_t(u)u+\nabla_Sh_t(u)$.
	Setting $t=0$ gives \eqref{ac:first-variation}.
	Differentiation yields
	\begin{align*}
		\left.\partial_t x_t\right|_{t=0}
		&=fx+h_K\nabla_Sf,\\
		\left.\frac d{dt}Q_{h_t}\right|_{t=0}
		&=fQ_{h_K}+h_K\nabla_S^2f
		+\nabla_Sh_K\otimes\nabla_Sf+\nabla_Sf\otimes\nabla_Sh_K.
	\end{align*}
	The cofactor matrix $(\det Q_{h_K})Q_{h_K}^{-1}$ is divergence
	free on the sphere; see \cite[(4.3)]{ChengYau}.
	We differentiate $J_w'(t)$ at $t=0$ and integrate the term
	containing $\nabla_S^2f$ by parts. The mixed terms involving
	$\nabla_Sh_K$ cancel. Since the differential of $x$ is $Q_{h_K}$,
	the chain rule gives
	\[
	\left\langle Q_{h_K}^{-1}\nabla_S(w\circ x),\nabla_Sf\right\rangle
	=\nabla w(x)\cdot\nabla_Sf.
	\]
	Thus the terms containing $\nabla w(x)\cdot\nabla_Sf$ also
	cancel, yielding \eqref{ac:second-variation}.
\end{proof}

The following consequence relates the support-function variation
to a Neumann problem.

\begin{lemma}\label{ac:reilly}
	Suppose that
	\begin{equation}\label{ac:normalization}
		\int_{\partial K}b\,\dd\mathcal H^{n-1}=0,
		\qquad
		\frac1{V(K)}\int_{\partial K}
		\frac{b^2}{h_K\circ\nu_K}\,\dd\mathcal H^{n-1}=1.
	\end{equation}
	Let $D_0=-\left.\frac{d^2}{dt^2}\log V(K_t)\right|_{t=0}$.
	If $v$ is the solution of
	\[
	\Delta v=0\quad\hbox{in }K,\qquad
	\partial_{\nu_K}v=b\quad\hbox{on }\partial K,\qquad
	\int_Kv\,\dd x=0,
	\]
	then
	\begin{align}
		\frac1{V(K)}\int_{\Sn}h_K^2
		\langle Q_{h_K}^{-1}\nabla_Sf,\nabla_Sf\rangle
		\det Q_{h_K}\,\dd\sigma
		&=n+D_0,\label{ac:unweighted-energy}\\
		\frac1{V(K)}\int_K|D^2v|^2\,\dd x
		&\le 1+D_0.\label{ac:neumann-bound}
	\end{align}
If $K$ and $f$ are invariant under a subgroup
$G\le O(n)$, then so is $v$.
\end{lemma}

\begin{proof}
	The first condition in \eqref{ac:normalization} ensures that
	the Neumann problem has a solution
	(see, e.g., \cite{KolesnikovMilmanBoundary}).
	The normalization $\int_Kv\,\dd x=0$ makes the solution unique.
	Taking $w=1$ in Lemma~\ref{ac:weighted-variation},
	we have $J_1(t)=V(K_t)$. Formula
	\eqref{ac:unweighted-energy} then follows from
	\eqref{ac:second-variation} and both conditions in
	\eqref{ac:normalization}.
	
	To prove \eqref{ac:neumann-bound}, we first express the second
	variation of $V(K_t)$ as an integral over $\partial K$:
	\begin{equation}\label{ac:boundary-variation}
		-V(K)D_0=\int_{\partial K}\left[
		\frac{b^2}{h_K\circ\nu_K}+Hb^2
		-\langle\mathrm{II}^{-1}\nabla_{\partial K}b,
		\nabla_{\partial K}b\rangle
		\right]\dd\mathcal H^{n-1},
	\end{equation}
	where $H$ is the sum of the principal curvatures and $\mathrm{II}$
	is the positive definite second fundamental form.
	To see this, taking $w=1$ in
	\eqref{ac:weighted-first-variation} and differentiating at $t=0$ gives
	\[
	\left.\frac{d^2}{dt^2}V(K_t)\right|_{t=0}
	=\int_{\Sn}\left[
	h_Kf^2+h_Kf\,\tr\bigl(Q_{h_K}^{-1}Q_{h_Kf}\bigr)
	\right]\det Q_{h_K}\,\dd\sigma.
	\]
	Using $Q_{h_Kf}=\nabla_S^2(h_Kf)+h_KfI$ and the divergence-free
	property of $(\det Q_{h_K})Q_{h_K}^{-1}$, we integrate by parts
	and then change variables by $y=x(u)$ to obtain the boundary
	integral in \eqref{ac:boundary-variation}.
	The definition of $D_0$ and the first condition in
	\eqref{ac:normalization} give
	$\left.\frac{d^2}{dt^2}V(K_t)\right|_{t=0}=-V(K)D_0$,
	which proves \eqref{ac:boundary-variation}.
	
	Since $\Delta v=0$ and $\partial_{\nu_K}v=b$,
	Reilly's formula \cite[Theorem~1]{Reilly} yields
	\begin{align*}
		\int_K|D^2v|^2\,\dd x
		&=\int_{\partial K}\left[
		2\langle\nabla_{\partial K}b,\nabla_{\partial K}v\rangle
		-\mathrm{II}(\nabla_{\partial K}v,\nabla_{\partial K}v)-Hb^2
		\right]\dd\mathcal H^{n-1}\\
		&\le\int_{\partial K}\left[
		\langle\mathrm{II}^{-1}\nabla_{\partial K}b,
		\nabla_{\partial K}b\rangle-Hb^2
		\right]\dd\mathcal H^{n-1}\\
		&=V(K)(1+D_0).
	\end{align*}
	The inequality follows by completing the square using the
	positive definiteness of $\mathrm{II}$, and the last equality
	follows from \eqref{ac:boundary-variation} and the second
	condition in \eqref{ac:normalization}.
	
	Finally, suppose that $K$ and $f$ are $G$-invariant.
	Then $b$ is also $G$-invariant.
	For every $g\in G$, the function $v\circ g$ satisfies the same
	Neumann problem and has zero mean on $K$.
	By uniqueness, $v\circ g=v$, so $v$ is $G$-invariant.
\end{proof}

We next represent log-concave probability measures using gradients
of convex functions. Let $\Omega\subset\Rn$ be open and convex,
and let
\[
\dd\mu(x)=Z^{-1}e^{-V(x)}\mathbf1_\Omega(x)\dd x,
\qquad Z=\int_\Omega e^{-V(x)}\dd x,
\]
where $V:\Omega\to\mathbb R$ is convex and $0<Z<\infty$.
Suppose that $\mu$ is centered, that is,
$\int x\dd\mu(x)=0$.

A convex function $\varphi:\Rn\to\mathbb R$ satisfying
\begin{equation}\label{ac:moment-pushforward}
	(\nabla\varphi)_\#(e^{-\varphi(z)}\dd z)=\mu,
	\qquad \int_{\Rn}e^{-\varphi(z)}\dd z=1
\end{equation}
is called a \emph{moment potential} of $\mu$.
The pushforward identity means that
\begin{equation}\label{ac:moment-integration}
	\int_\Omega q(x)\,\dd\mu(x)
	=\int_{\Rn}q(\nabla\varphi(z))e^{-\varphi(z)}\,\dd z
\end{equation}
for every measurable function $q:\Rn\to\mathbb R$ satisfying
$\int_\Omega |q(x)|\,\dd\mu(x)<\infty$.

If $\varphi\in C^2(\Rn)$, $D^2\varphi>0$, and
$\nabla\varphi:\Rn\to\Omega$ is a diffeomorphism,
the change of variables $x=\nabla\varphi(z)$ gives
\begin{equation}\label{ac:moment-equation}
	\det D^2\varphi(z)
	=Z\exp\{V(\nabla\varphi(z))-\varphi(z)\}.
\end{equation}

The moment potentials used below are unique up to translations
in $z$; see Cordero-Erausquin and Klartag
\cite[Theorem~2]{CEK}.
We choose the translation so that $\varphi$ attains its minimum
at $z=0$.

\begin{lemma}\label{ac:moment-bounds}
	Let $G\le O(n)$ have no nonzero fixed points.
	In each of the following cases, the probability measure $\mu$
	has a strictly convex moment potential $\varphi$.
	After translating its argument so that $\varphi$ attains its
	minimum at the origin, $\varphi$ is $G$-invariant.
	\begin{enumerate}
		\item
		Let $K$ be a $G$-invariant convex body, and let $V$ be convex
		and $G$-invariant on $K$, with a smooth extension to a
		neighborhood of $K$. Define
		\[
		\dd\mu(x)=Z^{-1}e^{-V(x)}\mathbf1_K(x)\,\dd x,
		\qquad
		Z=\int_K e^{-V(x)}\,\dd x.
		\]
		Then $\varphi\in C^\infty(\Rn)$,
		$\nabla\varphi:\Rn\to\operatorname{int}K$ is a
		diffeomorphism, and
		\begin{equation}\label{ac:bounded-moment-cap}
			0<D^2\varphi\le2R(K)^2I,
			\qquad R(K)=\max_{x\in K}|x|.
		\end{equation}
		
		\item
		Let $V\in C^k(\Rn)$, where $k\ge8$ is an integer.
		Suppose that $V$ is $G$-invariant and
		$D^2V\ge\gamma I$ for some $\gamma>0$.
		Define
		\[
		\dd\mu(x)=Z^{-1}e^{-V(x)}\,\dd x,
		\qquad
		Z=\int_{\Rn}e^{-V(x)}\,\dd x.
		\]
		Then
		$\varphi\in C^{k+1,\alpha}_{\mathrm{loc}}(\Rn)$
		for every $0<\alpha<1$,
		$\nabla\varphi(\Rn)=\Rn$, and
		\begin{equation}\label{ac:soft-moment-cap}
			0<D^2\varphi\le4\gamma^{-1}I.
		\end{equation}
		If $V\in C^\infty(\Rn)$, then
		$\varphi\in C^\infty(\Rn)$.
	\end{enumerate}
\end{lemma}

\begin{proof}
	Each measure $\mu$ in the statement is $G$-invariant.
Hence $\int_{\Rn}x\,\dd\mu(x)$ is fixed by every element of $G$
and therefore equals zero.
In (1), by \cite[Theorem~1.1]{BermanBerndtsson}, there is a
smooth moment potential $\varphi$ such that
$\nabla\varphi:\Rn\to\operatorname{int}K$ is a diffeomorphism.
Since $D^2\varphi>0$, Klartag's estimate
$\Delta\varphi\le2R(K)^2$
\cite[Theorem~1]{KlartagMoment} gives
\eqref{ac:bounded-moment-cap}.
	
	We record estimates used in the proof of (2) and in
	Section~\ref{ac:section-limit}.
	Suppose that $\varphi$ is a $C^2$ moment potential of a probability
	measure $\mu$, with its minimum attained at the origin, and set
	$g=\varphi-\varphi(0)$.
	Convexity gives
\begin{equation}\label{ac:convexity}
	z\cdot\nabla\varphi(z)\ge g(z)\ge0,
	\qquad
	g(y)\ge\bigl(\nabla\varphi(z)\cdot y\bigr)_+
	-z\cdot\nabla\varphi(z).
\end{equation}
Convexity and $\int_{\Rn}e^{-\varphi}\,\dd z=1$ imply
$e^{-\varphi(z)}\le C_\varphi e^{-c_\varphi|z|}$
for some $c_\varphi,C_\varphi>0$.
Applying the divergence theorem to $ze^{-\varphi(z)}$
on $RB^n$ and letting $R\to\infty$, we obtain
\begin{equation}\label{ac:source-gradient-integral}
	\int_{\Rn}z\cdot\nabla\varphi(z)e^{-\varphi(z)}\,\dd z=n.
\end{equation}
Integrating the second inequality in \eqref{ac:convexity}
with respect to $e^{-\varphi(z)}\,\dd z$ and using
\eqref{ac:source-gradient-integral} and
\eqref{ac:moment-integration}, we obtain
\begin{equation}\label{ac:source-coercivity}
	g(y)\ge\int_{\Rn}(x\cdot y)_+\,\dd\mu(x)-n.
\end{equation}
	If, in addition, $D^2\varphi\le4\gamma^{-1}I$ and $\mu$ is absolutely continuous with density
	bounded below by $a>0$ on a ball $rB^n$, then
	\[
	\int_{\Rn}(x\cdot y)_+\,\dd\mu(x)
	\ge a\int_{rB^n}(x\cdot y)_+\,\dd x=c|y|
	\]
	for some $c>0$ depending only on $n,a,r$.
By \eqref{ac:source-coercivity} and Taylor's formula at the
minimum point $0$, we obtain
	\begin{equation}\label{ac:source-bounds}
		c|z|-n\le g(z)\le2\gamma^{-1}|z|^2,
		\qquad |\varphi(0)|\le C,
	\end{equation}
	where $C$ depends only on $n,\gamma,a,r$.
	The bound on $\varphi(0)$ follows by applying the two bounds on $g$
	to $e^{\varphi(0)}=\int_{\Rn}e^{-g(z)}\,\dd z$.
	
	For (2), let $V\in C^k(\Rn)$, $k\ge8$.
Choose a nonnegative $O(n)$-invariant function
$\eta\in C_c^\infty(\Rn)$ supported in $B^n$, with $\int_{\Rn}\eta\,\dd x=1$, and define, for
	$0<\epsilon<1$,
	\[
V_\epsilon(x)=
\int_{\Rn}V(x-\epsilon y)\eta(y)\,\dd y.
\]
By the standard properties of convolution, $V_\epsilon$ is smooth and $G$-invariant,
	$D^2V_\epsilon\ge\gamma I$, and
	$V_\epsilon\to V$ locally in $C^k$.
	Set
	\[
	Z_\epsilon=\int_{\epsilon^{-1}B^n}e^{-V_\epsilon(x)}\,\dd x,
	\qquad
	\dd\mu_\epsilon(x)=Z_\epsilon^{-1}e^{-V_\epsilon(x)}
	\mathbf1_{\epsilon^{-1}B^n}(x)\,\dd x.
	\]
	Applying the existence result in (1) to $\epsilon^{-1}B^n$
	and $V_\epsilon$ gives a smooth moment potential
	$\varphi_\epsilon$ of $\mu_\epsilon$.
	By translating the argument of $\varphi_\epsilon$,
	we may assume that $\varphi_\epsilon$ attains its minimum
	at the origin.
	By \cite[Proposition~2 and Remark~1]{KlartagMoment},
\begin{equation}\label{ac:approx-moment-cap}
	0<D^2\varphi_\epsilon\le4\gamma^{-1}I.
\end{equation}
	
	The $G$-invariance of $V_\epsilon$ gives
	$\nabla V_\epsilon(0)=0$.
	Since $V_\epsilon$ is uniformly bounded on $B^n$ and
	$D^2V_\epsilon\ge\gamma I$, we have
	\begin{equation}\label{ac:approx-density-bound}
		e^{-V_\epsilon(x)}\le Ce^{-\gamma|x|^2/2},
		\qquad x\in\Rn,
	\end{equation}
and hence
	\begin{equation}\label{ac:approx-normalizing-bounds}
		c\le Z_\epsilon\le C,
	\end{equation}
	where $c,C>0$ are independent of $\epsilon\in(0,1)$.
	These bounds also give a common positive lower bound for
	the densities of $\mu_\epsilon$ on $B^n$.
Dominated convergence gives $Z_\epsilon\to Z>0$.
	
	Applying \eqref{ac:source-bounds} to $\varphi_\epsilon$
	and $\mu_\epsilon$ with $r=1$, and using
	\eqref{ac:approx-moment-cap} and
	$\nabla\varphi_\epsilon(0)=0$, we obtain
	\begin{equation}\label{ac:approx-potential-bounds}
		e^{-\varphi_\epsilon(z)}\le Ce^{-c|z|},
		\qquad
		|\nabla\varphi_\epsilon(z)|\le4\gamma^{-1}|z|.
	\end{equation}
	Here $c,C>0$ are independent of $\epsilon\in(0,1)$.

On every fixed ball $RB^n$, \eqref{ac:source-bounds} gives
a uniform upper bound for $\varphi_\epsilon$.
Equations \eqref{ac:approx-density-bound} and
\eqref{ac:approx-normalizing-bounds} give uniform lower
bounds for $V_\epsilon$ and $Z_\epsilon$, respectively.
Thus \eqref{ac:moment-equation} gives a uniform positive
lower bound for $\det D^2\varphi_\epsilon$ on $RB^n$.
Combining this with \eqref{ac:approx-moment-cap}, we obtain
\begin{equation}\label{ac:approx-local-ellipticity}
	\lambda_R I\le D^2\varphi_\epsilon\le4\gamma^{-1}I
	\quad\text{on }RB^n,
\end{equation}
where $\lambda_R>0$ is independent of $\epsilon\in(0,1)$.

The bounds \eqref{ac:source-bounds} and
\eqref{ac:approx-local-ellipticity}, together with
$V_\epsilon\to V$ locally in $C^k$ and interior estimates
for the logarithmic form of \eqref{ac:moment-equation},
give, after passing to a subsequence as $\epsilon\to0$,
$\varphi_\epsilon\to\varphi$ in $C^2_{\mathrm{loc}}(\Rn)$;
see \cite[Theorem~17.14]{GilbargTrudinger}.
The limit attains its minimum at the origin and satisfies
\eqref{ac:moment-equation} and \eqref{ac:soft-moment-cap}.
Further interior regularity gives
$\varphi\in C^{k+1,\alpha}_{\mathrm{loc}}(\Rn)$ for every
$0<\alpha<1$, and $\varphi\in C^\infty(\Rn)$ if
$V\in C^\infty(\Rn)$;
see \cite[Lemma~17.16]{GilbargTrudinger}.

Since $Z_\epsilon\to Z>0$,
\eqref{ac:approx-density-bound} and
\eqref{ac:approx-potential-bounds} justify dominated
convergence on both sides of \eqref{ac:moment-integration}
for every bounded continuous function $q$.
Thus \eqref{ac:moment-pushforward} holds, and $\varphi$
is a moment potential of $\mu$.

Since $\mu$ has a positive density everywhere,
\eqref{ac:moment-pushforward} implies that
$\nabla\varphi(\Rn)$ is dense in $\Rn$. Given $x_0\in\Rn$, the density of $\nabla\varphi(\Rn)$
allows us to choose finitely many points
$z_1,\ldots,z_m\in\Rn$ such that $x_0$ lies in the interior
of the convex hull of
$\nabla\varphi(z_1),\ldots,\nabla\varphi(z_m)$.
The supporting planes to $\varphi$ at these points give
\[
\varphi(z)-x_0\cdot z\ge\delta|z|-C
\qquad(z\in\Rn)
\]
for some $\delta>0$ and $C<\infty$.
Thus the function $z\mapsto\varphi(z)-x_0\cdot z$
attains its minimum at a point $z_0$, where
$\nabla\varphi(z_0)=x_0$.
Hence $\nabla\varphi(\Rn)=\Rn$.

Finally, in either case, for every $A\in G$,
the function $\varphi\circ A$ is a moment potential of $\mu$
and has its unique minimum at the origin.
Uniqueness up to translation
\cite[Theorem~2]{CEK} therefore gives
$\varphi\circ A=\varphi$.
\end{proof}

For the following moment-coordinate calculations, let
$\Omega=\nabla\varphi(\Rn)$ and assume that
$\nabla\varphi:\Rn\to\Omega$ is a diffeomorphism. Set
\begin{equation}\label{ac:moment-coordinates}
	x=\nabla\varphi(z),\qquad \rho(z)=e^{-\varphi(z)},\qquad
	\tau(z)=D_z^2\varphi(z),\qquad M(z)=\tau(z)^{-1}.
\end{equation}
Here $z\in\Rn$ and $x\in\Omega$ are called the \emph{source}
and \emph{target} coordinates, respectively.

When $\tau$ and $M$ are written as functions of $x$, we mean
\[
\tau(x)=D^2\varphi\big((\nabla\varphi)^{-1}(x)\big),
\qquad M(x)=\tau(x)^{-1}.
\]
Conversely, a function of $x$ is expressed in $z$ by substituting
$x=\nabla\varphi(z)$. We use the same notation in both coordinates;
the subscripts $x$ and $z$ on derivatives specify the variable.
These conventions apply componentwise to vectors and matrices.

Let $\mu$ be the probability measure with moment potential
$\varphi$. For a $\mu$-integrable function $F$, write
\begin{equation}\label{ac:coordinate-integration}
	\mathbb EF=\int_\Omega F(x)\,\dd\mu(x)
	=\int_{\Rn}F(\nabla\varphi(z))\rho(z)\,\dd z,
\end{equation}
where $\rho$ is defined in \eqref{ac:moment-coordinates}
and the second equality follows from \eqref{ac:moment-integration}.
When an integrand is written in $z$, $\mathbb E$ denotes
integration against $\rho(z)\,\dd z$.
We write $\|\cdot\|_2$ for the $L^2(\mu)$ norm, with the same
coordinate convention, and
$\Var_\mu(F)=\mathbb EF^2-(\mathbb EF)^2$.

For a $C^1$ vector field $Y:\Omega\to\Rn$, define
\begin{equation}\label{ac:weighted-divergence}
	\delta_\mu Y=\nabla_xV\cdot Y-\operatorname{div}_xY.
\end{equation}
Integration by parts gives
\begin{equation}\label{ac:weighted-adjunction}
	\int_\Omega g\,\delta_\mu Y\,\dd\mu
	=\int_\Omega\langle\nabla_xg,Y\rangle\,\dd\mu
	\qquad(g\in C_c^\infty(\Omega)).
\end{equation}
For a matrix-valued function, $\delta_\mu$ is applied to each row.
Differentiating \eqref{ac:moment-equation} gives
\begin{equation}\label{ac:stein}
	\delta_\mu\tau=x.
\end{equation}
Integration by parts with respect to $z$ also gives
\begin{equation}\label{ac:stein-integration}
	\mathbb E[xg]=\mathbb E[\tau\nabla_xg]
	\qquad(g\in C_c^1(\Rn)).
\end{equation}
Integration by parts is justified by inserting compactly
supported cutoffs in $z$, using $\int_{\Rn}\rho\,\dd z=1$
and the boundedness of $\tau$.
A matrix-valued function satisfying \eqref{ac:stein-integration}
is called a Stein kernel; see \cite{Fathi}.
For matrices, write $C:D=\tr(C^{\mathsf T}D)$ and $|C|^2=C:C$.
The corresponding differential operator is
\begin{equation}\label{ac:operator}
	Aa=\delta_\mu(\tau\nabla_xa)
	=x\cdot\nabla_xa-\tau:D_x^2a
	\qquad(a\in C^2(\Omega)).
\end{equation}
All coordinate indices range from $1$ to $n$, and repeated
indices are summed.

The following remainder estimate is based on the tensor
calculation in \cite[Section~6]{OpenAILogBM} and will be used
in Section~\ref{ac:section-limit}.

\begin{lemma}\label{ac:tensor}
	Let $\gamma>0$ and define, for $x\in\Rn$,
	\begin{equation}\label{ac:homogeneous-potential}
		V(x)=\frac\gamma2|x|^2+
		\int_\Theta\psi_\theta(x)\,\dd\varsigma(\theta),
	\end{equation}
	where $(\Theta,\varsigma)$ is a finite measure space and
	$\psi_\theta$ is a measurable family of nonnegative convex
	functions positively homogeneous of the same degree $m>1$.
	Assume that $\psi_\theta\in C^8(\Rn)$ and
	\begin{equation}\label{ac:family-regularity}
		\int_\Theta\|\psi_\theta\|_{C^8(RB^n)}
		\,\dd\varsigma(\theta)<\infty
		\qquad(R>0).
	\end{equation}
	Let
	\[
	\dd\mu(x)=Z^{-1}e^{-V(x)}\,\dd x,
	\qquad Z=\int_{\Rn}e^{-V(x)}\,\dd x.
	\]
	Suppose that $\mu$ is centered and has a moment potential
	$\varphi\in C^6(\Rn)$.
	Assume that $\tau=D_z^2\varphi$ is positive definite and bounded,
	and that $\nabla\varphi:\Rn\to\Rn$ is a diffeomorphism.
	
	Let $\theta\mapsto c_\theta\in\R$ be bounded and measurable,
	and put
	$F(x)=\int_\Theta c_\theta\psi_\theta(x)\,\dd\varsigma(\theta)$.
	Put $U=F-\mathbb EF$.
	
	For $a\in C_c^\infty(\Rn)$ define
	\begin{equation}\label{ac:fields}
		P=\tau D_x^2a,\qquad
		B=P\tau,\qquad W=\delta_\mu B,\qquad u=\delta_\mu W.
	\end{equation}
Here $P,B$ are matrix-valued functions, $W$ is vector-valued,
and $u$ is real-valued.
Then $B$ is symmetric, and for every $g\in C^2(\Rn)$,
\begin{equation}\label{ac:field-adjunction}
	u=A(A-I)a,\qquad
	\mathbb E(ug)=\mathbb E(W\cdot\nabla_xg)
	=\mathbb E(B:D_x^2g),
\end{equation}
where $A$ is defined in \eqref{ac:operator}.
Moreover,
	\begin{equation}\label{ac:tensor-bound}
		\gamma\mathbb E|W|^2+\frac12\mathbb E\mathcal D(P)
		\le\int_\Theta c_\theta^2\mathbb E\psi_\theta\,
		\dd\varsigma(\theta)-\mathbb EU^2+\|u-U\|_2^2,
	\end{equation}
	where
	\begin{equation}\label{ac:derivative-form}
		\mathcal D(P)=M_{ij}\tau_{kr}M_{\ell s}
		(\partial_{z_\ell}P_{ik})(\partial_{z_s}P_{jr}).
	\end{equation}

\end{lemma}

\begin{proof}
	The functions $P,B,W,u$ have compact support in $x$ and,
	after composition with the diffeomorphism $\nabla\varphi$,
	also in $z$. 
	We write $a_{ij}=\partial_{x_i}\partial_{x_j}a$ and
	$a_{ijk}=\partial_{x_i}\partial_{x_j}\partial_{x_k}a$.
	The adjoint of $\partial_{z_k}$ in $L^2(\rho\,\dd z)$ is
	$x_k-\partial_{z_k}$. From \eqref{ac:stein} and the chain rule,
	\begin{equation}\label{ac:source-divergence}
		W_i=x_kP_{ik}-\partial_{z_k}P_{ik}
		=\partial_{z_i}\big(((A-I)a)\circ\nabla\varphi\big).
	\end{equation}
	Indeed, both sides of the second equality expand to
	\[
	x_k\tau_{ij}a_{jk}
	-(\partial_{z_i}\tau_{jk})a_{jk}
	-\tau_{ij}\tau_{\ell k}a_{j\ell k}.
	\]
	By the chain rule, \eqref{ac:source-divergence} gives
	$W=\tau\nabla_x((A-I)a)$, hence $u=A(A-I)a$.
	Two integrations by parts give the integral identities in
	\eqref{ac:field-adjunction}. Taking $g$ affine shows that
	$u$ is orthogonal to all affine functions.
	
Differentiating $u=\delta_\mu W$ and applying
\eqref{ac:weighted-adjunction} twice gives
	\begin{equation}\label{ac:divergence-bochner}
		\mathbb Eu^2=\mathbb E\left[
		W^{\mathsf T}(D_x^2V)W+\tr((D_xW)^2)\right].
	\end{equation}
	Here $(D_xW)_{ij}=\partial_{x_j}W_i$, and $(D_xW)^2$ is
	the matrix square.
	
	We next prove the remainder estimate
	\begin{equation}\label{ac:tensor-remainder}
		T:=\mathbb E\left[
		\tr((D_xW)^2)-\tr\bigl(MB(D_x^2V)B\bigr)\right]
		\ge\frac12\mathbb E\mathcal D(P).
	\end{equation}
	For this calculation, write
	\[
	H=D_x^2a,\qquad R=D_zW-B,\qquad
	C_{ijk}=\partial_{z_i}\partial_{z_j}\partial_{z_k}\varphi,
	\qquad (C_i)_{jk}=C_{ijk}.
	\]
	Here $(D_zW)_{ij}=\partial_{z_j}W_i$, and functions defined in
	$x$ are evaluated at $x=\nabla\varphi(z)$.
	By \eqref{ac:source-divergence},
	\[
	R_{i\ell}=(x_k-\partial_{z_k})\partial_{z_\ell}P_{ik}.
	\]
	The second equality in \eqref{ac:source-divergence} shows that
	$D_zW$ is symmetric. Since $B$ is symmetric, so is $R$.
The chain rule gives $D_xW=(D_zW)M=(B+R)M$.
Using $MBM=H$ and integrating the cross term
$2\tr(HR)$ by parts against $\rho\,\dd z$, we obtain
	\begin{equation}\label{ac:derivative-energy-expansion}
		\begin{aligned}
			\mathbb E\tr((D_xW)^2)
			=\mathbb E\big[&\tr(MBMB)+\tr(MRMR)\\
			&+2(\partial_{z_k}H_{i\ell})(\partial_{z_\ell}P_{ik})\big].
		\end{aligned}
	\end{equation}
	
Differentiating the logarithm of \eqref{ac:moment-equation}
in $z_i$ and using $\partial_{z_i}M=-MC_iM$ gives
	\[
	\tau_{ik}\partial_{x_k}V=x_i+\tr(MC_i),
	\qquad
	(\partial_{z_d}-x_d)M_{dk}=-\partial_{x_k}V.
	\]
	Differentiating the logarithm of \eqref{ac:moment-equation}
	in $z_i$ and $z_j$ gives
	\[
	(\tau(D_x^2V)\tau-\tau)_{ij}
	=(\partial_{z_d}-x_d)(M_{dk}C_{ijk})
	-\tr(MC_iMC_j).
	\]
	Multiplying by $(H\tau H)_{ij}$, summing over $i,j$, and
	integrating by parts against $\rho\,\dd z$, we obtain
	\begin{equation}\label{ac:potential-energy-expansion}
		\begin{aligned}
			\mathbb E\tr\bigl(MB(D_x^2V)B\bigr)
			=\mathbb E\big[&\tr(MBMB)
			-\partial_{z_d}(H\tau H)_{ij}M_{dk}C_{ijk}\\
			&-(H\tau H)_{ij}\tr(MC_iMC_j)\big].
		\end{aligned}
	\end{equation}
	Subtracting \eqref{ac:potential-energy-expansion} from
	\eqref{ac:derivative-energy-expansion} gives
	\begin{equation}\label{ac:remainder-expansion}
		\begin{aligned}
			T=\mathbb E\big[&\tr(MRMR)
			+2(\partial_{z_k}H_{i\ell})(\partial_{z_\ell}P_{ik})\\
			&+\partial_{z_d}(H\tau H)_{ij}M_{dk}C_{ijk}
			+(H\tau H)_{ij}\tr(MC_iMC_j)\big].
		\end{aligned}
	\end{equation}
	
	We estimate the three terms following $\tr(MRMR)$ in
	\eqref{ac:remainder-expansion} pointwise.
These terms and $\mathcal D(P)$ are unchanged under
$z=L\widetilde z$, $\widetilde x=L^{\mathsf T}x$,
where $L$ is a constant invertible  matrix.
Tildes denote quantities in the new coordinates.
	The function $a$ is expressed as
	$\widetilde a(\widetilde x)=a(L^{-\mathsf T}\widetilde x)$.
	The chain rule gives
	\[
	\begin{aligned}
		\widetilde\tau&=L^{\mathsf T}\tau L,
		&\widetilde M&=L^{-1}ML^{-\mathsf T},\\
		\widetilde H&=L^{-1}HL^{-\mathsf T},
		&\widetilde P&=L^{\mathsf T}PL^{-\mathsf T},
	\end{aligned}
	\]
	and substitution verifies the invariance of the three terms
	and $\mathcal D(P)$.
Fix $z_0$ and take $L=\tau(z_0)^{-1/2}$.
At the corresponding point in the transformed coordinates,
$\tau=M=I$; we omit tildes.
	Set
	\[
	J_{ijk}=H_{i\ell}C_{\ell jk}.
	\]
	The derivatives $a_{ijk}$ are symmetric in all three indices,
	and $J_{ijk}=J_{ikj}$.
	Differentiating $H=D_x^2a$ and $P=\tau H$ gives
	\[
	\partial_{z_k}H_{i\ell}=a_{i\ell k},
	\qquad
	\partial_{z_\ell}P_{ik}=a_{ik\ell}+J_{ki\ell}.
	\]
	Hence \eqref{ac:derivative-form} becomes
	\[
	\mathcal D(P)=\sum_{i,j,k}(a_{ijk}+J_{jik})^2.
	\]
	Expanding the three terms, with the derivatives of $\tau$
	retained in the middle identity, gives
	\[
	\begin{aligned}
		2(\partial_{z_k}H_{i\ell})(\partial_{z_\ell}P_{ik})
		&=2\sum_{i,j,k}a_{ijk}^2
		+2\sum_{i,j,k}a_{ijk}J_{ijk},\\
		\partial_{z_d}(H\tau H)_{ij}C_{ijd}
		&=2\sum_{i,j,k}a_{ijk}J_{ijk}
		+\sum_{i,j,k}J_{ijk}J_{jik},\\
		(H^2)_{ij}\tr(C_iC_j)&=\sum_{i,j,k}J_{ijk}^2.
	\end{aligned}
	\]
	By the stated symmetries, the sum of these three right-hand
	sides equals
	\begin{equation}\label{ac:pointwise-remainder-squares}
		\frac12\mathcal D(P)
		+\frac16\sum_{i,j,k}
		(3a_{ijk}+J_{ijk}+J_{jik}+J_{kij})^2
		\ge\frac12\mathcal D(P).
	\end{equation}
	Since $z_0$ was arbitrary, the coordinate invariance gives
	the same lower bound at every point in the original coordinates.
	Moreover,
	\[
	\tr(MRMR)=|M^{1/2}RM^{1/2}|^2\ge0
	\]
	because $R$ is symmetric and $M$ is positive definite.
	Combining this with \eqref{ac:remainder-expansion} and
	\eqref{ac:pointwise-remainder-squares} proves
	\eqref{ac:tensor-remainder}.
	
	It remains to complete the squares in
	\eqref{ac:divergence-bochner}. Put $H_\theta=D_x^2\psi_\theta\ge0$.
	Since $V(x)\ge\gamma|x|^2/2$, every nonnegative power of $|x|$ is
	integrable with respect to $\mu$.
	Using homogeneity, this integrability and the boundedness
	of $\tau$, we apply \eqref{ac:stein-integration} with
	$g=\partial_{x_i}\psi_\theta$ by cutoff approximation in $x$.
	Homogeneity and \eqref{ac:family-regularity} also justify
	exchanging the integrations over $x$ and $\theta$ below.
	Homogeneity gives
	\[
	x\cdot\nabla_x\psi_\theta=m\psi_\theta,
	\qquad H_\theta x=(m-1)\nabla_x\psi_\theta.
	\]
	Using \eqref{ac:stein-integration} and
	\eqref{ac:field-adjunction}, we obtain
	\begin{equation}\label{ac:homogeneous-identities}
		\begin{aligned}
			\mathbb E\tr(\tau H_\theta)&=m\mathbb E\psi_\theta,\\
			\mathbb E(B:H_\theta)&=\mathbb E(W\cdot\nabla_x\psi_\theta)
			=\mathbb E(u\psi_\theta),\\
			\mathbb E(x^{\mathsf T}H_\theta x)&=m(m-1)\mathbb E\psi_\theta,\\
			\mathbb E(x^{\mathsf T}H_\theta W)&=(m-1)\mathbb E(u\psi_\theta).
		\end{aligned}
	\end{equation}
Using the definition of $T$ in \eqref{ac:tensor-remainder},
together with \eqref{ac:divergence-bochner},
\eqref{ac:homogeneous-potential}, and
\eqref{ac:homogeneous-identities}, we obtain
	\begin{align}
		&\int_\Theta c_\theta^2\mathbb E\psi_\theta\,
		\dd\varsigma-\mathbb EU^2+\|u-U\|_2^2\notag\\
		&=T+\gamma\mathbb E\big[|BM^{1/2}|^2+|W|^2\big]\notag\\
		&\quad+\int_\Theta\mathbb E\left[
		\left|H_\theta^{1/2}
		\left(B-\frac{c_\theta}{m}\tau\right)M^{1/2}\right|^2
		+\left|H_\theta^{1/2}
		\left(W-\frac{c_\theta}{m}x\right)\right|^2
		\right]\dd\varsigma.\label{ac:completed-squares}
	\end{align}
Indeed, the cross terms from the two squares inside
the integral over $\Theta$ sum to
\[
-2\int_\Theta c_\theta\mathbb E(u\psi_\theta)\,
\dd\varsigma
=-2\mathbb E(uF)=-2\mathbb E(uU),
\]
since $U=F-\mathbb EF$ and $\mathbb Eu=0$.
The terms containing $c_\theta^2$ sum to
$\int_\Theta c_\theta^2\mathbb E\psi_\theta\,\dd\varsigma$.
	All square terms in \eqref{ac:completed-squares} are
	nonnegative. Together with \eqref{ac:tensor-remainder},
	this proves \eqref{ac:tensor-bound}.
\end{proof}

The next lemma provides the approximation by $A(A-I)a$
needed in Section~\ref{ac:section-limit}.

\begin{lemma}\label{ac:range}
	Let $G,\mu,\varphi$ be as in Lemma~\ref{ac:moment-bounds}(2),
	with the minimum of $\varphi$ at the origin, and let $A$ be
	the differential operator defined in \eqref{ac:operator}.
	For every $U\in L^2(\mu)$ satisfying
	$\mathbb EU=0$ and $\mathbb E(xU)=0$, there exist
	$a_j\in C_c^\infty(\Rn)$ such that
	\begin{equation}\label{ac:range-density}
		\|A(A-I)a_j-U\|_2\longrightarrow0
		\qquad(j\to\infty).
	\end{equation}
	If $U$ is $G$-invariant, the functions $a_j$ can be chosen
	$G$-invariant.
\end{lemma}

\begin{proof}
	Consider the symmetric bilinear form
	\begin{equation}\label{ac:range-form}
		\mathcal E(a,b)
		=\int_{\Rn}\langle\tau\nabla_xa,\nabla_xb\rangle\,\dd\mu,
		\qquad a,b\in C_c^\infty(\Rn).
	\end{equation}
	This form is closable in $L^2(\mu)$.
	We retain the notation $\mathcal E$ for its closure, whose
	domain is the completion of $C_c^\infty(\Rn)$ in the norm
	$(\|a\|_2^2+\mathcal E(a,a))^{1/2}$.
	The associated nonnegative self-adjoint operator in $L^2(\mu)$
	is again denoted by $A$.
	By integration by parts, it acts by \eqref{ac:operator}
	on $C_c^\infty(\Rn)$.
	
	We first prove that, for every $v\in\operatorname{Dom}(A^2)$,
	there are $v_j\in C_c^\infty(\Rn)$ such that
	\begin{equation}\label{ac:graph-density}
		\|v_j-v\|_2+\|A^2v_j-A^2v\|_2\longrightarrow0
		\qquad(j\to\infty).
	\end{equation}
	This is convergence in the graph norm
	$\|v\|_2+\|A^2v\|_2$.
	Define $e^{-tA}$ and $\cos(t\sqrt A)$ by the spectral theorem,
	and set $\Lambda=4\gamma^{-1}$, so that
	$\tau\le\Lambda I$ by \eqref{ac:soft-moment-cap}.
	For $v\in L^2(\mu)$ and a bounded Lipschitz function $\ell$
	with $|\nabla\ell|\le1$, integration by parts and
	completion of a square give
	\[
	\frac{d}{dt}\|e^{s\ell}e^{-tA}v\|_2^2
	\le2\Lambda s^2\|e^{s\ell}e^{-tA}v\|_2^2
	\qquad(s\in\R,\ t>0).
	\]
	If the supports of $v,w\in L^2(\mu)$ have Euclidean distance $d$,
	take
	$\ell(x)=\min\{d,\operatorname{dist}(x,\operatorname{supp}v)\}$.
	Integrating in $t$ and optimizing in $s$ yields
	\begin{equation}\label{ac:semigroup-bound}
		|\langle e^{-tA}v,w\rangle_{L^2(\mu)}|
		\le\exp\!\left(-\frac{d^2}{4\Lambda t}\right)
		\|v\|_2\|w\|_2
		\qquad(t>0).
	\end{equation}
	By \eqref{ac:semigroup-bound} and
	\cite[Theorem~3.4]{CoulhonSikora}, if $f\in L^2(\mu)$ is
	supported in $RB^n$, then
	\begin{equation}\label{ac:wave-support}
		\operatorname{supp}\bigl(\cos(t\sqrt A)f\bigr)
		\subset(R+\sqrt\Lambda\,|t|)B^n
		\qquad(t\in\R).
	\end{equation}
	
	Choose an even $\eta\in C_c^\infty(\R)$ supported in $[-1,1]$,
	with $\int_{\R}\eta(t)\,\dd t=1$, and define the operator
	\begin{equation}\label{ac:wave-average}
		B_\delta=\int_{\R}\delta^{-1}\eta(t/\delta)
		\cos(t\sqrt A)\,\dd t,
		\qquad\delta>0.
	\end{equation}
	The spectral theorem and the rapid decay of the Fourier
	transform of $\eta$ show that, for fixed $\delta>0$,
	$B_\delta$ maps $L^2(\mu)$ continuously into
	$\operatorname{Dom}(A^2)$ with its graph norm.
	Moreover, $B_\delta v\to v$ in this norm as $\delta\downarrow0$
	for every $v\in\operatorname{Dom}(A^2)$.
	For fixed $\delta$, set $v_R=\mathbf1_{RB^n}v$.
	Then $B_\delta v_R\to B_\delta v$ in the same norm as $R\to\infty$.
	Since $\eta(t/\delta)=0$ for $|t|>\delta$,
	\eqref{ac:wave-support} and \eqref{ac:wave-average} give
	\[
	\operatorname{supp}(B_\delta v_R)
	\subset(R+\sqrt\Lambda\,\delta)B^n.
	\]
	The coefficients of $A$ are locally $C^3$, and $\tau$ is
	uniformly positive definite on compact sets.
	Applying local elliptic regularity successively to
	$A(B_\delta v_R)$ and $B_\delta v_R$ gives square-integrable
	weak derivatives of $B_\delta v_R$ up to order four;
	see \cite[Section~8.3]{GilbargTrudinger}.
	Since $B_\delta v_R$ has compact support and $A^2$ is a
	fourth-order differential operator with locally bounded
	coefficients, smoothing by convolution gives $C_c^\infty$
	approximations in the graph norm of $A^2$.
	Choosing $\delta$ small, then $R$ large, and finally the
	convolution scale small proves \eqref{ac:graph-density}.
	By the spectral theorem,
	$\operatorname{Dom}(A(A-I))=\operatorname{Dom}(A^2)$
	with equivalent graph norms. Hence $C_c^\infty(\Rn)$ is
	also dense in $\operatorname{Dom}(A(A-I))$ for its graph norm.
	
	We next identify the functions satisfying $Av=0$ or $Av=v$.
	Choose $\chi\in C_c^\infty(\Rn)$ with $0\le\chi\le1$,
	$\chi=1$ on $B^n$, and $\operatorname{supp}\chi\subset2B^n$,
	and set $\chi_R(x)=\chi(x/R)$.
	Since $\tau$ is bounded and
	$\int_{\Rn}|x|^2\,\dd\mu(x)<\infty$, the functions
	$\chi_R$ and $x_i\chi_R$ are Cauchy in the norm defining
	the closed form domain as $R\to\infty$.
	Their $L^2(\mu)$ limits are $1$ and $x_i$, respectively,
	so $1,x_1,\ldots,x_n$ belong to this domain.
	For every $b$ in the closed form domain,
	\eqref{ac:stein-integration} and continuity give
	\[
	\mathcal E(1,b)=0,\qquad
	\mathcal E(x_i,b)=\langle x_i,b\rangle_{L^2(\mu)}.
	\]
	By the definition of the associated operator,
	$1,x_1,\ldots,x_n\in\operatorname{Dom}(A)$ and
	\begin{equation}\label{ac:affine-eigenfunctions}
		A1=0,\qquad Ax_i=x_i\quad(1\le i\le n).
	\end{equation}
	If $Av=0$, then $\mathcal E(v,v)=0$.
	The positive definiteness of $\tau$ forces the weak gradient
	of $v$ to vanish, so $v$ is constant.
	
	The proofs of \eqref{ac:source-divergence} and
	\eqref{ac:field-adjunction} use only the moment equation and
	compact support, so these identities apply here.
	For $a\in C_c^\infty(\Rn)$, taking $g=a$ in
	\eqref{ac:field-adjunction} gives
	\begin{equation}\label{ac:moment-bochner}
		\|Aa\|_2^2-\langle a,Aa\rangle_{L^2(\mu)}
		=\int_{\Rn}|\tau^{1/2}D_x^2a\,\tau^{1/2}|^2\,\dd\mu.
	\end{equation}
	If $Av=v$, then $v\in\operatorname{Dom}(A^2)$.
	Choose $v_j$ as in \eqref{ac:graph-density};
	then $Av_j\to v$ in $L^2(\mu)$.
	By \eqref{ac:moment-bochner} and the positive lower bounds
	for $\tau$ and the density of $\mu$ on compact sets,
	$D_x^2v_j\to0$ locally in $L^2(\dd x)$.
	Since $v_j\to v$ locally in $L^2(\dd x)$, the distributional
	Hessian of $v$ vanishes.
	Thus $v$ is affine, and \eqref{ac:affine-eigenfunctions}
	shows that its constant term is zero.
	
	The spectral theorem therefore gives
	$\ker(A(A-I))=\operatorname{span}\{1,x_1,\ldots,x_n\}$.
	Since the closure of the range of a self-adjoint operator
	is the orthogonal complement of its kernel,
	the graph-norm density proved above yields
	\begin{equation}\label{ac:range-identity}
		\overline{A(A-I)C_c^\infty(\Rn)}^{\,L^2(\mu)}
		=\{1,x_1,\ldots,x_n\}^{\perp},
	\end{equation}
	where the orthogonal complement is taken in $L^2(\mu)$.
	The assumptions on $U$ now give \eqref{ac:range-density}.
	
	If $U$ is $G$-invariant, it is also $\overline G$-invariant
	by continuity of the group action on $L^2(\mu)$.
	Average each $a_j$ over $\overline G$ as in
	\eqref{pre:group-average}.
	The averages remain smooth and compactly supported because
	$\overline G$ is compact.
	The $G$-invariance of $\mu$ and $\varphi$ makes averaging
	an $L^2(\mu)$ contraction commuting with $A$.
	Since averaging fixes $U$, \eqref{ac:range-density}
	also holds for the averaged functions.
\end{proof}

\section{Passage to a convex body}\label{ac:section-limit}

We now pass the moment-coordinate estimate \eqref{ac:tensor-bound}
to a weighted measure on a convex body, retaining the control of
the derivatives of the matrix field needed in Section~\ref{gg:section-gap}.
Let $K\in\Koo$ be smooth with positive Gauss curvature and let
$f\in C^\infty(\Sn)$. Choose $t_0>0$ small enough that
$h_t=h_Ke^{tf}$ is the support function of a smooth body $K_t$
with positive Gauss curvature for $|t|\le t_0$.
Its normal velocity at $t=0$ is
\[
b(y)=h_K(\nu_K(y))f(\nu_K(y)),\qquad y\in\partial K.
\]
Fix $\gamma>0$ and let $w_\gamma(x)=e^{-\gamma|x|^2/2}$
for $x\in\Rn$. Put
\[
Z(t)=\int_{K_t}w_\gamma(x)\,\dd x,\qquad
D_\gamma=-(\log Z)''(0).
\]
The following lemma uses high powers to approximate the weighted
volume $Z(t)$ together with its first two derivatives.

\begin{lemma}\label{ac:power-approx}
	For  integers $m\to\infty$, set
	\begin{align*}
		\psi_{m,u,t}(x)&=
		\left(\frac{\langle x,u\rangle_+}{h_K(u)e^{tf(u)}}\right)^m,
		&H_{m,t}(x)&=\int_{\Sn}\psi_{m,u,t}(x)\,\dd\sigma_0(u),\\
		V_{m,t}(x)&=\frac\gamma2|x|^2+H_{m,t}(x),
		&Z_m(t)&=\int_{\Rn}e^{-V_{m,t}(x)}\dd x.
	\end{align*}
	Write $\mu_m=Z_m(0)^{-1}e^{-V_{m,0}}\dd x$ and
	\[
	F_m=\partial_tV_{m,t}|_{t=0}
	=-m\int_{\Sn}f(u)\psi_{m,u,0}\,\dd\sigma_0(u).
	\]
	Then, on $[-t_0,t_0]$,
	\begin{equation}\label{ac:C2-approx}
		\int_{\Rn}g e^{-V_{m,t}}\dd x
		\longrightarrow\int_{K_t}g w_\gamma\,\dd x
		\quad\hbox{in }C^2\hbox{ as a function of }t
	\end{equation}
	for $g\in C_c^\infty(\Rn)$ and for $g=1$. Moreover,
	\begin{equation}\label{ac:flux-measure-limit}
		\int_{\Rn}gF_m\,\dd\mu_m
		\longrightarrow
		-Z(0)^{-1}\int_{\partial K}gbw_\gamma\,
		\dd\mathcal H^{n-1}
	\end{equation}
	for $g\in C_c^\infty(\Rn)$ and for $g=1$.
	In particular,
	\begin{equation}\label{ac:mean-limit}
		\mathbb E_{\mu_m}F_m\longrightarrow-\bar b,
		\qquad
		\bar b=Z(0)^{-1}\int_{\partial K}bw_\gamma\,
		\dd\mathcal H^{n-1}.
	\end{equation}
	Furthermore,
	\begin{equation}\label{ac:deficit-limit}
		D_m:=m^2\int_{\Sn}f(u)^2\mathbb E_{\mu_m}\psi_{m,u,0}
		\dd\sigma_0(u)-\Var_{\mu_m}(F_m)
		\longrightarrow D_\gamma.
	\end{equation}
	The densities of $\mu_m$ converge in $L^1((1+|x|)\dd x)$ to
	$Z(0)^{-1}\mathbf1_Kw_\gamma$.
\end{lemma}

\begin{proof}
	For $v\in\Sn$, let
	$\rho_t(v)=\max\{r\ge0:rv\in K_t\}$ be the radial function
	of $K_t$, and put $R_m(t,v)=H_{m,t}(v)^{-1/m}$.
	The function $u\mapsto\langle v,u\rangle_+/h_t(u)$ attains
	its maximum $\rho_t(v)^{-1}$ uniquely at
	$u_0=\nu_{K_t}(\rho_t(v)v)$. Direct differentiation gives
	\[
	\left.\nabla_S^2\log
	\frac{\langle v,u\rangle}{h_t(u)}\right|_{u=u_0}
	=-\frac{Q_{h_t}(u_0)}{h_t(u_0)}.
	\]
	These Hessians are uniformly negative definite for
	$|t|\le t_0$ and $v\in\Sn$.
	Choose local coordinates $y$ centered at $u_0$.
	The coordinate change can be chosen to depend smoothly
	on $(t,v)$ in a parameter neighborhood, with
	\[
	\log\!\left(
	\frac{\rho_t(v)\langle v,u\rangle}{h_t(u)}
	\right)=-\frac12|y|^2.
	\]
	A finite cover of $[-t_0,t_0]\times\Sn$ gives uniform upper
	and positive lower bounds for the spherical area densities
	in these coordinates, and uniform bounds for their first
	two $t$ derivatives. Split $\rho_t(v)^mH_{m,t}(v)$ using
	a fixed smooth cutoff in $y$, equal to one near $0$ and
	supported in the coordinate neighborhood. In the local
	integral, the substitution $y=m^{-1/2}\xi$ leaves only
	the spherical area density dependent on $t$.
	Where the cutoff differs from one,
	$\rho_t(v)\langle v,u\rangle_+/h_t(u)$ is uniformly below one,
	so the remainder and its first two $t$ derivatives are
	uniformly bounded in absolute value by $Ce^{-cm}$ for some
	$c,C>0$. Thus $m^{(n-1)/2}\rho_t(v)^mH_{m,t}(v)$ has uniform
	positive upper and lower bounds and uniformly bounded first
	two $t$ derivatives. Since
	$R_m/\rho_t=(\rho_t^mH_{m,t})^{-1/m}$, these bounds give
	\begin{equation}\label{ac:radial-power-convergence}
		\partial_t^jR_m(t,v)\longrightarrow\partial_t^j\rho_t(v),
		\qquad j=0,1,2,
	\end{equation}
	uniformly for $|t|\le t_0$ and $v\in\Sn$.
	
Using $e^{-a}=\int_a^\infty e^{-s}\,ds$ and the
homogeneity of $H_{m,t}$, we obtain in polar coordinates
	\begin{equation}\label{ac:radial-power-formula}
		\int_{\Rn}g e^{-V_{m,t}}\dd x
		=\int_{\Sn}\int_0^\infty e^{-s}
		\int_0^{s^{1/m}R_m(t,v)}
		g(rv)e^{-\gamma r^2/2}r^{n-1}\,
		\dd r\,\dd s\,\dd\sigma(v).
	\end{equation}
	By \eqref{ac:radial-power-convergence}, the inner integral in
	\eqref{ac:radial-power-formula} and its first two $t$ derivatives
	converge uniformly in $(t,v)$ for each $s>0$.
	The factor $e^{-\gamma r^2/2}$ and $s^{j/m}\le1+s^j$, $j=1,2$,
	give the common bound $C(1+s^2)$, independent of $m,t,v$.
	Dominated convergence with weight $e^{-s}$ then proves \eqref{ac:C2-approx}.
	
The convergence of the first derivatives in
\eqref{ac:C2-approx}, together with \eqref{ac:first-variation},
gives \eqref{ac:flux-measure-limit} and \eqref{ac:mean-limit}.
	
	Differentiation under the integral gives
	$D_m=-(\log Z_m)''(0)$, so \eqref{ac:deficit-limit} follows
	from \eqref{ac:C2-approx} with $g=1$.
	Finally, $H_{m,0}(x)\to0$ for $x\in\operatorname{int}K$.
	For $x\notin K$, the inequality $\langle x,u\rangle>h_K(u)$
	holds on a nonempty open subset of $\Sn$, so
	$H_{m,0}(x)\to\infty$. Hence $e^{-H_{m,0}}\to\mathbf1_K$
	almost everywhere. Together with $Z_m(0)\to Z(0)>0$,
	dominated convergence using the integrable bound
	$C(1+|x|)w_\gamma(x)$ proves the stated weighted $L^1$ convergence.
\end{proof}

We now pass \eqref{ac:tensor-bound} to the weighted measure on
$K$ and identify the limiting boundary flux.

\begin{proposition}\label{ac:hard-flux}
	Let $G\le O(n)$ have no nonzero fixed points.
	Let $K\in\KG$ be smooth with positive Gauss curvature,
	and let $f\in C^\infty(\Sn)$ be $G$-invariant.
	Fix $\gamma>0$, and let $\varphi$ be the
	 moment potential of
	\[
	\dd\mu=Z^{-1}\mathbf1_K(x)e^{-\gamma|x|^2/2}\dd x,
	\qquad Z=Z(0)=\int_K e^{-\gamma|x|^2/2}\dd x,
	\]
	with its minimum at the origin. As in \eqref{ac:moment-coordinates},
	put $x=\nabla\varphi(z)$,
	$\rho=e^{-\varphi}$, $\tau=D_z^2\varphi$ and $M=\tau^{-1}$.
	There exist a matrix field
	$P=P(z)\in H^1_{\mathrm{loc}}(\Rn;\R^{n\times n})$
	and a vector field $W=W(x)\in L^2(\mu)$
	such that $P\tau$ is symmetric and
	\begin{equation}\label{ac:equivariance}
		P(sz)=sP(z)s^{-1},\qquad W(sx)=sW(x)\qquad(s\in G).
	\end{equation}
	They satisfy
	\begin{align}
		W_a(x(z))&=P_{ak}(z)x_k(z)-\partial_{z_k}P_{ak}(z),
		\label{ac:hard-divergence}\\
		\gamma\int_K|W|^2\dd\mu
		+\frac12\int_{\Rn}\mathcal D(P)\rho\,\dd z
		&\le D_\gamma,\label{ac:hard-energy}\\
		\int_KW\cdot\nabla g\,\dd\mu
		&=-\frac1Z\int_{\partial K}gbw_\gamma\,
		\dd\mathcal H^{n-1}
		+\bar b\int_Kg\,\dd\mu
		\label{ac:hard-adjunction}
	\end{align}
	for every $g\in C_c^\infty(\Rn)$.
	Here $\mathcal D(P)$ is given by \eqref{ac:derivative-form},
	$b$ is the normal velocity defined above, and
	$\bar b=Z^{-1}\int_{\partial K}bw_\gamma\dd\mathcal H^{n-1}$.
	Furthermore, $0<\tau\le2R(K)^2I$.
	The pointwise identities are understood almost everywhere.
\end{proposition}

Identity \eqref{ac:hard-adjunction} is the weak formulation of
$\delta_\mu W=\bar b$ in $\operatorname{int}K$ and
$W\cdot\nu_K=-b$ on $\partial K$, with $\delta_\mu$ defined
in \eqref{ac:weighted-divergence}.

\begin{proof}
	Use the approximations in Lemma~\ref{ac:power-approx} with 
	$m\ge10$. The measures $\mu_m$ are $G$-invariant, hence
	centered. Since $s\mapsto s_+^m$ is $C^{m-1}$ and
	$D^2V_{m,0}\ge\gamma I$, the finite-regularity statement in
	Lemma~\ref{ac:moment-bounds}(2) applies.
Let $\varphi_m$ be the  moment potential
of $\mu_m$, with its minimum at the origin, and put
$x_m=\nabla\varphi_m$, $\rho_m=e^{-\varphi_m}$ and
$\tau_m=D^2\varphi_m$. In particular,
	$\tau_m\le4\gamma^{-1}I$.
Since $H_{m,0}\le1$ on $K$ and $Z_m(0)\to Z>0$,
the densities of $\mu_m$ have a common positive lower bound
on a fixed ball centered at the origin and contained in $K$.
By \eqref{ac:source-bounds},
\begin{equation}\label{ac:uniform-source-tails}
	c|z|-C\le\varphi_m(z)\le C+2\gamma^{-1}|z|^2
\end{equation}
for some constants $c,C>0$ independent of $m$.
The uniform Hessian bound and \eqref{ac:uniform-source-tails}
give a subsequence $\varphi_m\to\varphi_*$ in $C^1_{\mathrm{loc}}$,
with $\varphi_*$ convex.
By dominated convergence and the convergence of $\mu_m$ in
Lemma~\ref{ac:power-approx}, the probability normalization and
\eqref{ac:moment-pushforward} hold for $\varphi_*$ and $\mu$.
Thus $\varphi_*$ is a moment potential of $\mu$ and attains
its minimum at the origin. Since $\varphi$ has its unique
minimum at the origin, uniqueness up to translation
\cite[Theorem~2]{CEK} gives $\varphi_*=\varphi$.
By Lemma~\ref{ac:moment-bounds}(1), $x=\nabla\varphi$ is a
diffeomorphism from $\Rn$ onto $\operatorname{int}K$,
and $\tau\le2R(K)^2I$.
	
	For each fixed $R>0$, $x_m\to x$ uniformly on $RB^n$.
	Since $x(RB^n)$ is a compact subset of $\operatorname{int}K$,
	the sets $x_m(RB^n)$ lie in a fixed compact subset of
	$\operatorname{int}K$ for all large $m$.
	The ratios $\langle y,u\rangle_+/h_K(u)$ therefore have
	a common upper bound smaller than one for $y$ in this
	compact set and $u\in\Sn$.
	Hence $H_{m,0}$ and its derivatives of every fixed order
	converge to zero exponentially, since differentiation
	introduces only a fixed power of $m$.
	Moreover, the moment equation \eqref{ac:moment-equation} gives
	\[
	\det D^2\varphi_m
	=Z_m(0)\exp\{V_{m,0}(x_m)-\varphi_m\}\ge c_R>0.
	\]
	Together with the upper Hessian bound, this gives local uniform
	ellipticity. Interior estimates for the logarithmic form of
	\eqref{ac:moment-equation} give, after passing to a subsequence,
	\begin{equation}\label{ac:moment-hessian-convergence}
		\tau_m\longrightarrow\tau
		\quad\text{locally uniformly on }\Rn;
	\end{equation}
	see \cite[Theorem~17.14]{GilbargTrudinger}.
	
Set $U_m=F_m-\mathbb E_{\mu_m}F_m$.
Since $F_m$ and $\mu_m$ are $G$-invariant and $G$ has no
nonzero fixed points, $\mathbb E_{\mu_m}(xU_m)=0$.
Let $A_m$ be the operator \eqref{ac:operator} for $\mu_m$.
For each $m$, applying Lemma~\ref{ac:range} to the $G$-invariant
function $U_m$ gives a $G$-invariant $a_m\in C_c^\infty(\Rn)$
such that
\begin{equation}\label{ac:range-approximation}
	u_m:=A_m(A_m-I)a_m,\qquad
	\|u_m-U_m\|_{L^2(\mu_m)}\le m^{-1}.
\end{equation}
	Apply Lemma~\ref{ac:tensor} with
	$(\Theta,\varsigma)=(\Sn,\sigma_0)$,
	$c_u=-mf(u)$, $\psi_u=\psi_{m,u,0}$ and $a=a_m$,
	and define $P_m,W_m$ by \eqref{ac:fields}.
	In source coordinates,
	$P_m(z)=\tau_m(z)\bigl(D_x^2a_m\bigr)(x_m(z))$.
	Let $\mathcal D_m$ be the quadratic form
	\eqref{ac:derivative-form} with $\tau=\tau_m$ and
	$M=\tau_m^{-1}$.
	The $G$-invariance of $\varphi_m$ and $a_m$ gives the
	transformation laws \eqref{ac:equivariance} for $P_m,W_m$.
Combining \eqref{ac:tensor-bound} with \eqref{ac:range-approximation}
and the definition of $D_m$ in \eqref{ac:deficit-limit}, we obtain
	\begin{equation}\label{ac:soft-energy}
		\gamma\|W_m\|_{L^2(\mu_m)}^2
		+\frac12\int_{\Rn}\mathcal D_m(P_m)\rho_m\,\dd z
		\le D_m+m^{-2}.
	\end{equation}
	
We now establish local $H^1$ bounds for $P_m$.
On each fixed ball $RB^n$,
\eqref{ac:moment-hessian-convergence} and $\tau>0$ give
$\mathcal D_m(P_m)\ge c_R|\nabla_zP_m|^2$
for some $c_R>0$ independent of $m$.
Since $\rho_m$ has a uniform positive lower bound there
and $D_m\to D_\gamma$, \eqref{ac:soft-energy} bounds
$\nabla_zP_m$ in $L^2(RB^n)$.
Let $C_m$ be the average of $P_m$ on $B^n$.
The Poincar\'e inequality bounds $P_m-C_m$ in $L^2(B^n)$,
and \eqref{ac:source-divergence} gives
\[
C_mx_m=W_m\circ x_m+\operatorname{div}_zP_m
-(P_m-C_m)x_m.
\]
Here the matrix divergence is taken row by row, and the
right-hand side is bounded in $L^2(B^n)$.
Since $x_m\to x$ uniformly on $B^n$ and
$x(\operatorname{int}B^n)$ is open,
$|C_m|\le C\|C_mx_m\|_{L^2(B^n)}$
with $C$ independent of $m$, so $C_m$ is bounded.
For each fixed $R\ge1$, the Poincar\'e inequality gives
$\|P_m-C_m\|_{L^2(RB^n)}
\le C_R\|\nabla_zP_m\|_{L^2(RB^n)}$,
with $C_R$ independent of $m$.
Together with the boundedness of $C_m$, this gives local
$H^1$ bounds for $P_m$.
After passing to a subsequence, $P_m\to P$ weakly in
$H^1_{\mathrm{loc}}$ and strongly in $L^2_{\mathrm{loc}}$.
Since $P_m\tau_m\to P\tau$ locally in $L^2$,
the symmetry of $P_m\tau_m$ passes to $P\tau$.
	
	The fields $W_m(x_m(z))\sqrt{\rho_m(z)}$ are bounded
	in the fixed space $L^2(\dd z)$.
	After passing to a further subsequence,
	\eqref{ac:source-divergence} identifies their weak limit as
	$W(x(z))\sqrt{\rho(z)}$, where $W\in L^2(\mu)$ is given by
	\eqref{ac:hard-divergence}.
Writing the $W_m$-term in source coordinates, we apply weak
lower semicontinuity to both terms in
\eqref{ac:soft-energy} on $RB^n$.
Letting $R\to\infty$ and using \eqref{ac:deficit-limit}
gives \eqref{ac:hard-energy}.
	The equivariance of $P_m,W_m$ passes to the limit,
	giving \eqref{ac:equivariance}.
	
For $g\in C_c^\infty(\Rn)$, dominated convergence using
\eqref{ac:uniform-source-tails} gives
$\nabla g(x_m)\sqrt{\rho_m}\to\nabla g(x)\sqrt{\rho}$
strongly in $L^2(\dd z)$.
Together with the weak convergence of $W_m(x_m)\sqrt{\rho_m}$,
this gives $\int W_m\cdot\nabla g\,\dd\mu_m
\to\int_K W\cdot\nabla g\,\dd\mu$.
By \eqref{ac:range-approximation}, replacing $u_m$ by $U_m$
in \eqref{ac:field-adjunction} changes the integral by at most
$m^{-1}\|g\|_\infty$.
Lemma~\ref{ac:power-approx} then yields
\eqref{ac:hard-adjunction}, completing the proof.
\end{proof}

\section{Uniform invariant spectral gap}\label{gg:section-gap}

We use the flux estimate to prove
$\lambda_1^G(K)\ge n+\beta_n$ uniformly over irreducible groups
$G\le O(n)$ and smooth $K\in\KG$ with positive Gauss curvature.
We first establish quantitative estimates for the moment potential.

\begin{lemma}\label{gg:moment-bounds}
	Let $G\le O(n)$ be irreducible, and let $K\in\KG$ satisfy
	$B^n\subset K\subset nB^n$. Suppose that $0<\gamma\le n^{-2}$, and set
	\[
	d\mu(x)=Z^{-1}e^{-\gamma|x|^2/2}\mathbf1_K(x)\,dx,
	\qquad Z=\int_K e^{-\gamma|x|^2/2}\,dx.
	\]
Let $\varphi$ be the moment potential of $\mu$ with its minimum
at the origin.
	Write $g=\varphi-\varphi(0)$, $\rho=e^{-\varphi}$, and
	$\tau=D^2\varphi$. Put
	\[
	N=10n,\qquad c=\frac1{12(n+1)},\qquad
	T=50n\log N,\qquad \Omega=\{g\le T\}.
	\]
	Then
	\begin{equation}\label{gg:g-growth}
		c|z|-n\le g(z)\le n|z|,
	\end{equation}
	and
	\begin{equation}\label{gg:normalizers}
		N^{-2n}\le e^{\varphi(0)}\le N^{4n}.
	\end{equation}
	Moreover,
\begin{equation}\label{gg:moment-core}
	\int_{\Omega^c}\rho\,dz\le N^{-24n},\qquad
	\operatorname{diam}\Omega\le N^5,\qquad
	N^{-54n}\le\rho\le N^{2n}\quad\hbox{on }\Omega,
\end{equation}
	and
	\begin{equation}\label{gg:hessian-core}
		0<\tau\le M_0I\quad\hbox{on }\Rn,
		\qquad \tau\ge m_0I\quad\hbox{on }\Omega,
	\end{equation}
where
\[
M_0=2n^2\le N^2,\qquad m_0=N^{-58n}.
\]
\end{lemma}

\begin{proof}
	Since $\mu$ is $G$-invariant and $G$ is irreducible, $\mu$ is centered.
	The moment potential is smooth, strictly convex and $G$-invariant,
	and $\nabla\varphi$ maps $\Rn$ onto the interior of $K$ by
	Lemma~\ref{ac:moment-bounds}(1).
	In particular, $|\nabla\varphi|\le n$, which gives
	the upper bound in \eqref{gg:g-growth}.
	
We first show that $\int_K(x\cdot v)_+\,d\mu(x)\ge c$ for every
unit vector $v$. Choose $\xi\in\{v,-v\}$ such that
$V(K\cap\{x\cdot\xi\ge0\})\ge V(K)/2$, and put $t=1/(n+1)$.
Since $\xi\in B^n\subset K$, convexity shows that
$x\mapsto(1-t)x+t\xi$ maps this set into
$K\cap\{x\cdot\xi\ge t\}$, with image volume at least
$(1-t)^nV(K)/2\ge V(K)/(2e)$.
Since $\mu$ is centered, $e^{-\gamma|x|^2/2}\ge1/2$ on $K$,
and $Z\le V(K)$, we obtain
\[
\int_K(x\cdot v)_+\,d\mu(x)
=\int_K(x\cdot\xi)_+\,d\mu(x)
\ge\frac1{4e(n+1)}\ge c.
\]
	
	Formula \eqref{ac:source-coercivity} now gives the lower bound in
	\eqref{gg:g-growth}. Since $e^{\varphi(0)}=\int_{\Rn}e^{-g}\,dz$,
	integration of the two bounds in polar coordinates gives
	\[
	\frac{\omega_n n!}{n^n}
	\le e^{\varphi(0)}
	\le e^n\omega_n n!c^{-n}.
	\]
	The elementary bounds
	\[
	N^{-n}\le(2/\sqrt n)^n\le\omega_n\le2^n,
	\qquad n!\le n^n,
	\]
	yield \eqref{gg:normalizers}.
	
	Convexity and $g(0)=0$ imply $g(2z)\ge2g(z)$. Consequently,
	\[
	\int_{\{g>T\}}e^{-g}\,dz
	\le e^{-T/2}\int_{\Rn}e^{-g/2}\,dz
	\le2^ne^{-T/2}\int_{\Rn}e^{-g}\,dz.
	\]
	This proves the first bound in \eqref{gg:moment-core}.
	The remaining bounds follow from \eqref{gg:g-growth},
	\eqref{gg:normalizers}, and $2(T+n)/c\le N^5$.
	
	By \eqref{ac:bounded-moment-cap} and $K\subset nB^n$,
	we have $0<\tau\le M_0I$ on $\Rn$.
Since $Z\ge V(K)/2\ge\omega_n/2$, the moment equation
\eqref{ac:moment-equation} and the lower bound for $\rho$ in
\eqref{gg:moment-core} give
\[
\det\tau(z)
=Z\rho(z)e^{\gamma|\nabla\varphi(z)|^2/2}
\ge\frac{\omega_n}{2}N^{-54n},
\qquad z\in\Omega.
\]
Every eigenvalue of $\tau$ is at most $M_0$, so its smallest
eigenvalue on $\Omega$ is at least
\[
\frac{\omega_nN^{-54n}}{2M_0^{n-1}}
\ge\frac12N^{-57n+2}
\ge N^{-58n}=m_0.
\]
This proves \eqref{gg:hessian-core}.
	
\end{proof}

\begin{theorem}\label{gg:gap}
	Let $n\ge2$, and let $G\le O(n)$ be irreducible.
	For every smooth, strictly convex $K\in\KG$ with positive Gauss curvature,
	the invariant spectral gap defined in \eqref{pre:invariant-gap} satisfies
	\begin{equation}\label{gg:gap-bound}
		\lambda_1^G(K)\ge n+\beta_n,
		\qquad \beta_n=(10n)^{-300n}.
	\end{equation}
Moreover, $\lambda_1^G(K)=+\infty$ if and only if
$\overline G$ acts transitively on $\Sn$.
\end{theorem}

\begin{proof}
	If $\overline G$ acts transitively on $\Sn$, every smooth
	$G$-invariant function is constant, so $\lambda_1^G(K)=+\infty$.
	Otherwise, $\overline G$ has two distinct orbits on $\Sn$.
	These orbits are disjoint compact sets, so we can choose a smooth
	function equal to $0$ on one orbit and to $1$ on the other.
	Let $F$ be its average over $\overline G$, as in
	\eqref{pre:group-average}.
	Then $F$ is smooth and $G$-invariant, and still equals $0$
	on the first orbit and $1$ on the second.
	Set
	\(
	f=F-\int_{\Sn}F\,d\bar V_K.
	\)
	Then $f$ is smooth, $G$-invariant and nonzero, and satisfies
	$\int_{\Sn}f h_K\,dS_K=0$.
	Its Rayleigh quotient is finite, so
	\(
	\lambda_1^G(K)\le\mathcal R_K(f)<+\infty.
	\)
	
	By \eqref{pre:john-inclusions} and the dilation invariance
	of the Rayleigh quotient, we may assume that
	$B^n\subset K\subset nB^n$. Let $d\lambda=dx/V(K)$ be normalized volume on $K$.
	Let $f\in C^\infty(\Sn)$ be nonconstant and $G$-invariant.
	Subtract a constant and rescale $f$ so that the boundary function
	\[
	b(y)=h_K(\nu_K(y))f(\nu_K(y)),\qquad y\in\partial K,
	\]
	satisfies
	\begin{equation}\label{gg:normalization}
		\int_{\partial K}b\,d\mathcal H^{n-1}=0,
		\qquad \int_{\partial K}\frac{b^2}{h_K\circ\nu_K}\,d\mathcal H^{n-1}=V(K).
	\end{equation}
	For small $|t|$, let $K_t$ have support function $h_Ke^{tf}$.
	The unweighted identity \eqref{ac:unweighted-energy} gives
	\begin{equation}\label{gg:rayleigh-deficit}
		D_0:=-\left.\frac{d^2}{dt^2}\log V(K_t)\right|_{t=0}
		=\mathcal R_K(f)-n.
	\end{equation}
	Put $N=10n$, so that $\beta_n=N^{-300n}$.
	Suppose, for a contradiction, that $D_0\le\beta_n$.

	Let $u$ solve
	$\Delta u=0$ in $K$ and $\partial_{\nu_K}u=b$ on $\partial K$.
	The compatibility condition is the first identity in
	\eqref{gg:normalization}, and $u$ can be chosen $G$-invariant. Set
	\[
	E=\int_K|D^2u|^2\,d\lambda,\qquad
	Y=\int_K|\nabla u|^2\,d\lambda.
	\]
	By Lemma~\ref{ac:reilly},
	$E\le1+D_0\le2$. The vector $\int_K\nabla u\,d\lambda$ is fixed by $G$ and
	therefore vanishes. Applying the convex-domain Poincar\'e inequality
	\cite[Theorem~3.2]{Bebendorf} (see also \cite{PayneWeinberger})
	to the components of $\nabla u$ gives
	\[
	Y\le\left(\frac{\operatorname{diam}K}{\pi}\right)^2E
	\le n^2E\le2n^2.
	\]
	On the other hand, $h_K\ge1$ and the divergence theorem give
	\[
	1\le\frac1{V(K)}\int_{\partial K}(h_K\circ\nu_K)|\nabla u|^2\,d\mathcal H^{n-1}
	\le nY+2n\sqrt{EY}.
	\]
	It follows that
	\begin{equation}\label{gg:neumann-bounds}
		E\le2,\qquad \frac1{16n^2}\le Y\le2n^2.
	\end{equation}
	
	We apply Proposition~\ref{ac:hard-flux} with the fixed parameter $\gamma=\beta_n$.
	Thus
	\[
	w(x)=e^{-\beta_n|x|^2/2},\quad Z=\int_Kw\,dx,\quad
	d\mu=Z^{-1}\mathbf1_Kw\,dx,\quad
	\bar b=Z^{-1}\int_{\partial K}bw\,d\mathcal H^{n-1},
	\]
	and
	\[
	D_{\beta_n}=-\left.\frac{d^2}{dt^2}\log\int_{K_t}w\,dx\right|_{t=0}.
	\]
	Since $\beta_n\le n^{-2}$, we have $1/2\le w\le1$ on $K$. Hence
	\begin{equation}\label{gg:measure-comparison}
		\frac12\le\frac{d\mu}{d\lambda}=\frac{V(K)}Z w\le2.
	\end{equation}
	Since $\int_{\partial K}b\,d\mathcal H^{n-1}=0$, Cauchy's inequality gives
	\begin{equation}\label{gg:weighted-mean}
		|\bar b|
		\le\frac{\beta_n n^2}{2Z}
		\left(\int_{\partial K}\frac{b^2}{h_K\circ\nu_K}\,d\mathcal H^{n-1}\right)^{1/2}
		\left(\int_{\partial K}(h_K\circ\nu_K)\,d\mathcal H^{n-1}\right)^{1/2}
		\le\beta_n n^{5/2}.
	\end{equation}
From Lemma~\ref{ac:weighted-variation},
\eqref{ac:unweighted-energy} and \eqref{gg:normalization},
	using $w\le1$ in the nonnegative gradient term of $D_{\beta_n}$, we obtain
	\begin{equation}\label{gg:weighted-deficit}
		D_{\beta_n}\le\frac{V(K)}Z
		\bigl[D_0+n(1-\min_Kw)+\beta_n n^2\bigr]+\bar b^{\,2}
		\le8n^3\beta_n.
	\end{equation}
	Here we used $1-\min_Kw\le\beta_n n^2/2$ and
	\eqref{gg:weighted-mean} in the last inequality.
Let $\varphi$ be the moment potential of $\mu$ with its minimum
at the origin, and write $\rho=e^{-\varphi}$ and $\tau=D^2\varphi$.
Proposition~\ref{ac:hard-flux} gives $D_{\beta_n}\ge0$ and
a matrix field $P$ on $\Rn$ and a vector field $W$ on $K$
satisfying \eqref{ac:equivariance}.
By \eqref{ac:hard-energy} and \eqref{gg:weighted-deficit},
\begin{equation}\label{gg:flux-bounds}
	\|W\|_{L^2(\mu)}\le\sqrt{8n^3},\qquad
	\int_{\Rn}\mathcal D(P)\rho\,dz\le2D_{\beta_n},
\end{equation}
where $\mathcal D(P)$ is defined in \eqref{ac:derivative-form}.
	
Apply Lemma~\ref{gg:moment-bounds} with $\gamma=\beta_n$,
and use its constants. Put
$\Omega=\{\varphi-\varphi(0)\le T\}$ and
$\eta=\int_{\Omega^c}\rho\,dz$.
Then $\eta\le N^{-24n}$ by \eqref{gg:moment-core}.

Let $\bar P=|\Omega|^{-1}\int_\Omega P(z)\,dz$.
Since $P\tau$ is symmetric, \eqref{ac:equivariance} and the
$G$-invariance of $\varphi$ and $\Omega$ imply that
$\int_\Omega P\tau\,dz$ and $\int_\Omega\tau\,dz$
are symmetric matrices commuting with $G$.
Their eigenspaces are $G$-invariant, so irreducibility makes
both matrices scalar multiples of $I$; see
\cite[proof of Proposition~6.1]{ShanGroup}.
Since $\int_\Omega\tau\,dz$ is positive definite, there exists
$s\in\R$ such that $\int_\Omega(P-sI)\tau\,dz=0$.
Consequently,
\[
(\bar P-sI)\int_\Omega\tau\,dz
=-\int_\Omega(P-\bar P)\tau\,dz.
\]
Since $\int_\Omega\tau\,dz\ge m_0|\Omega|I$ and
$\tau\le M_0I$ on $\Omega$, Cauchy's inequality yields
\begin{equation}\label{gg:mean-bound}
	|\bar P-sI|\sqrt{|\Omega|}
	\le\frac{M_0}{m_0}\|P-\bar P\|_{L^2(\Omega)}.
\end{equation}
Combining \eqref{gg:mean-bound} with the Poincar\'e inequality
on the convex set $\Omega$, we obtain
\[
\|P-sI\|_{L^2(\Omega)}
\le(1+M_0/m_0)\operatorname{diam}(\Omega)
\|\nabla_zP\|_{L^2(\Omega)}.
\]
	On $\Omega$, the quadratic form $\mathcal D(P)$ is bounded below by
	$(m_0/M_0^2)|\nabla_zP|^2$. Hence \eqref{gg:flux-bounds} and the lower bound for $\rho$
	in \eqref{gg:moment-core} imply
\[
\|\nabla_zP\|_{L^2(\Omega)}
\le
M_0\left(\frac{2N^{54n}}{m_0}\right)^{1/2}
\sqrt{D_{\beta_n}}.
\]
	By \eqref{ac:hard-divergence},
	\[
	W(\nabla\varphi)-s\nabla\varphi
	=(P-sI)\nabla\varphi-\operatorname{div}_zP,
	\]
	where the matrix divergence is taken row by row.
	Since $|\nabla\varphi|\le n$ and
	$|\operatorname{div}_zP|\le\sqrt n\,|\nabla_zP|$,
	the preceding bounds for $P-sI$ and $\nabla_zP$, together with
	\eqref{gg:moment-core}, give
	\begin{align}
		e_*&:=\|W(\nabla\varphi)-s\nabla\varphi\|_{L^2(\Omega,\rho\,dz)}
		\notag\\
		&\le N^n
		\left[n\operatorname{diam}(\Omega)(1+M_0/m_0)+\sqrt n\right]
		M_0\left(\frac{2N^{54n}}{m_0}\right)^{1/2}
		\sqrt{D_{\beta_n}}
		\notag\\
		&\le N^{125n}\sqrt{D_{\beta_n}}\le N^{-23n}.
		\label{gg:scalar-approximation}
	\end{align}
	The three factors preceding $\sqrt{D_{\beta_n}}$ are bounded by
	$N^n$, $N^{58n+9}$, and $N^{56n+3}$, respectively. Their product is at
	most $N^{125n}$ for $n\ge2$. The last inequality in
	\eqref{gg:scalar-approximation} follows from \eqref{gg:weighted-deficit}.
	
	To control $s$, let
	$r_K(x)=\inf\{t>0:x\in tK\}$ and take
	$a=(1-r_K)_+$. The function $a$ is compactly supported and Lipschitz, with
	$a=0$ on $\partial K$ and $|\nabla a|\le1$.
	Smooth compactly supported convolution approximations of $a$
	converge uniformly to $a$, with gradients bounded by $1$
	and converging almost everywhere to $\nabla a$.
	Passing to the limit in \eqref{ac:hard-adjunction} gives
	the same identity for $a$. Homogeneity and \eqref{gg:measure-comparison} give
	\[
	-\int_Kx\cdot\nabla a\,d\mu
	=\int_Kr_K\,d\mu
	\ge\frac12\int_Kr_K\,d\lambda
	=\frac{n}{2(n+1)}\ge\frac13.
	\]
	Equations \eqref{ac:hard-adjunction} and
	\eqref{gg:scalar-approximation} therefore give
	\[
	\frac{|s|}{3}
	\le|\bar b|+e_*+\sqrt\eta
	\bigl(\|W\|_{L^2(\mu)}+n|s|\bigr).
	\]
	Since $n\sqrt\eta\le1/6$, \eqref{gg:weighted-mean},
	\eqref{gg:flux-bounds} and \eqref{gg:scalar-approximation} imply
	\begin{equation}\label{gg:s-bound}
		|s|\le6\left(\beta_n n^{5/2}+N^{-23n}
		+\sqrt{8n^3}N^{-12n}\right)
		\le N^{-8n}.
	\end{equation}
	
	To estimate $\int_{\nabla\varphi(\Omega^c)}
W\cdot\nabla u\,d\mu$, we first derive a relative isoperimetric
estimate. Put $D=\operatorname{diam}K$.
	For a relatively open set $A\subset K$ with smooth relative boundary
	meeting $\partial K$ transversely and $0<\lambda(A)\le1/2$, we claim that
	\begin{equation}\label{gg:relative-isoperimetry}
		\frac{\mathcal H^{n-1}(\partial A\cap\operatorname{int}K)}{V(K)}
		\ge\frac1{2D}\lambda(A)^{(n-1)/n}.
	\end{equation}
	Indeed, put $v=\lambda(A)$ and
	$A_r=\{x\in K:\operatorname{dist}(x,A)\le r\}$.
	Since $(1-t)A+tK\subset A_{tD}$, the Brunn--Minkowski inequality gives
	\[
	\lambda(A_{tD})\ge\bigl((1-t)v^{1/n}+t\bigr)^n.
	\]
	Taking the right derivative with respect to $r=tD$ at zero gives
	\[
	\frac{\mathcal H^{n-1}(\partial A\cap\operatorname{int}K)}{V(K)}
	\ge\frac nD\bigl(v^{(n-1)/n}-v\bigr).
	\]
	Since $v\le1/2$ and $n(1-2^{-1/n})\ge1/2$, this proves
	\eqref{gg:relative-isoperimetry}.
	
	By the definition of $Y$, Markov's inequality gives
	$\lambda(\{|\nabla u|^2>2Y\})\le1/2$.
For almost every $t>0$, the set
$\{x\in K:|\nabla u(x)|^2>2Y+t\}$ has a smooth relative boundary
meeting $\partial K$ transversely, by Sard's theorem applied to
$|\nabla u|^2$ in $\operatorname{int}K$ and on $\partial K$. Applying
	\eqref{gg:relative-isoperimetry} to these sets, and using
	the coarea formula and Minkowski's integral inequality, we obtain
	\[
	\bigl\|(|\nabla u|^2-2Y)_+\bigr\|_{L^{n/(n-1)}(\lambda)}
	\le2D\int_K\bigl|\nabla(|\nabla u|^2)\bigr|\,d\lambda
	\le4D\sqrt{EY}.
	\]
	Since $|\nabla u|^2\le2Y+(|\nabla u|^2-2Y)_+$ and $D\le2n$,
	\eqref{gg:neumann-bounds} gives
	\[
	\bigl\||\nabla u|^2\bigr\|_{L^{n/(n-1)}(\lambda)}
	\le2Y+4D\sqrt{EY}\le20n^2.
	\]
	The comparison \eqref{gg:measure-comparison} and H\"older's inequality
	on $\nabla\varphi(\Omega^c)$, whose $\mu$-measure is $\eta$ by the
	moment pushforward identity \eqref{ac:moment-pushforward}, yield
	\begin{equation}\label{gg:gradient-tail}
		\|\nabla u\|_{L^{2n/(n-1)}(\mu)}\le7n,
		\qquad
		\|\nabla u\|_{L^2(\nabla\varphi(\Omega^c),\mu)}
		\le7n\eta^{1/(2n)}.
	\end{equation}
	By \eqref{gg:measure-comparison} and \eqref{gg:neumann-bounds},
	$\|\nabla u\|_{L^2(\mu)}\le2n$. Combining this with
	\eqref{gg:flux-bounds}, \eqref{gg:scalar-approximation},
	\eqref{gg:s-bound} and \eqref{gg:gradient-tail}, we conclude that
	\begin{align}
		\left|\int_KW\cdot\nabla u\,d\mu\right|
		&\le2n(e_*+n|s|)+7n\sqrt{8n^3}\eta^{1/(2n)}\notag\\
		&\le2n(N^{-23n}+nN^{-8n})+7n\sqrt{8n^3}N^{-12}
		<\frac1{64n^2}.
		\label{gg:flux-upper}
	\end{align}
	
	Finally, subtract a constant from $u$ so that $\int_Ku\,d\mu=0$.
	The minimizing property of the mean, \eqref{gg:measure-comparison},
	and the convex-domain Poincar\'e inequality give
	\[
	\int_Ku^2\,d\mu\le4n^2\int_K|\nabla u|^2\,d\mu.
	\]
	Weighted integration by parts now yields
	\begin{align}
		\frac1Z\int_{\partial K}ubw\,d\mathcal H^{n-1}
		&=\int_K|\nabla u|^2\,d\mu
		-\beta_n\int_Ku\,x\cdot\nabla u\,d\mu\notag\\
		&\ge(1-2\beta_n n^2)\int_K|\nabla u|^2\,d\mu
		\ge\frac{1-2\beta_n n^2}{2}Y
		\ge\frac1{48n^2}.\label{gg:flux-lower}
	\end{align}
	The last inequality uses \eqref{gg:neumann-bounds} and
	$\beta_n\le(6n^2)^{-1}$.
Since $\int_Ku\,d\mu=0$, applying \eqref{ac:hard-adjunction}
to a smooth compactly supported extension of $u$ gives
$Z^{-1}\int_{\partial K}ubw\,d\mathcal H^{n-1}
=-\int_KW\cdot\nabla u\,d\mu$,
contradicting \eqref{gg:flux-upper} by \eqref{gg:flux-lower}.
Thus $D_0>\beta_n$ for every nonconstant $G$-invariant $f$
normalized as in \eqref{gg:normalization}.
Taking the infimum in \eqref{gg:rayleigh-deficit} and using
the definition \eqref{pre:invariant-gap}, we obtain \eqref{gg:gap-bound}.
\end{proof}

\section{The $L_p$ Minkowski inequality}\label{gg:section-global}

We now derive the $L_p$ Minkowski inequality from the uniform
spectral gap in Theorem~\ref{gg:gap}. We first record the variational
form of the existence result in \cite{ShanGroup}.

\begin{lemma}\label{gg:variational-existence}
	Let $G\le O(n)$ be irreducible, let $p<0$, and let $\mu$
	be a nonzero finite $G$-invariant Borel measure on $\Sn$. The functional
	\begin{equation}\label{tp:functional}
		J_{\mu,p}(M)=V(M)^{-p/n}\int_{\Sn}h_M^p\,d\mu,
		\qquad M\in\KG,
	\end{equation}
	attains its maximum. Every maximizer satisfies
	\begin{equation}\label{gg:euler-lagrange}
		S_pM=\frac{nV(M)}{\displaystyle\int_{\Sn}h_M^p\,d\mu}\,\mu.
	\end{equation}
	Consequently, there exists $K\in\KG$ such that $S_pK=\mu$.
\end{lemma}

	\begin{proof}
		Apply \cite[Proposition~5.4]{ShanGroup} to $\overline G$,
		with $q=n$ and $Q=B^n$.
		The functional considered there, evaluated at $h_M$, is
		$p^{-1}\log J_{\mu,p}(M)$. Since $p<0$, its minimizers
		are precisely the maximizers of $J_{\mu,p}$.
		The cited proposition, together with the dilation invariance
		of $J_{\mu,p}$, therefore gives the existence of a maximizer.
		The variational argument in the proof of
		\cite[Theorem~5.7]{ShanGroup} shows that every maximizer
		satisfies \eqref{gg:euler-lagrange}.
		For any such $M$, the scaling law \eqref{pre:scaling} shows that
		\[
		K=\left(
		\frac{\int_{\Sn}h_M^p\,d\mu}{nV(M)}
		\right)^{1/(n-p)}M
		\]
		satisfies $S_pK=\mu$.
	\end{proof}

For an irreducible group $G\le O(n)$, $p<0$, and $K,L\in\KG$,
setting $\mu=S_pK$ in \eqref{tp:functional} gives
\begin{equation}\label{tp:functional-ratio}
	\frac{J_{\mu,p}(L)}{J_{\mu,p}(K)}
	=\left(\frac{V(L)}{V(K)}\right)^{-p/n}I_p(K,L).
\end{equation}
Thus \eqref{intro:mixed} holds for fixed $K$ and every $L\in\KG$
if and only if $K$ maximizes $J_{\mu,p}$.

\begin{proposition}\label{gg:globalization}
	Let $G\le O(n)$ be irreducible. Suppose that $\eta>0$ and
	\begin{equation}\label{gg:assumed-gap}
		\lambda_1^G(K)\ge n+\eta
	\end{equation}
	for every smooth $G$-invariant convex body $K$ with positive
	Gauss curvature.
	Then, for $-\eta\le p<0$ and $K,L\in\KG$,
	\begin{equation}\label{gg:mixed}
		\int_{\Sn}\left(\frac{h_L}{h_K}\right)^p\,d\bar V_K
		\le\left(\frac{V(L)}{V(K)}\right)^{p/n}.
	\end{equation}
	If $-\eta<p<0$, equality holds if and only if $L$ is a
	positive dilate of $K$.
\end{proposition}

\begin{proof}
	Fix $-\eta<p<0$ and a smooth  positive $G$-invariant function
	$f$ on $\Sn$. We first establish uniqueness for the smooth
	$G$-invariant $L_p$ Minkowski problem by the continuity method.
	For $q\in[p,1]$, consider the equation
	\begin{equation}\label{gg:continuation-equation}
		h^{1-q}\det Q_h=f,\qquad h>0,\quad Q_h>0,
	\end{equation}
where $h=h_K$ is the smooth support function of  $K\in\KG$. For $z\in C^\infty(\Sn)$, define the linear operator
	\begin{equation}\label{gg:linearized-operator}
		\mathscr L_hz=\tr(Q_h^{-1}Q_{hz})-(n-1)z.
	\end{equation}
	This is the Hilbert--Brunn--Minkowski operator in the normalization
	of \cite[Section~2.3]{MilmanCentroAffine}.
	For fixed $q$, set $h_t=he^{tz}$ for sufficiently small $|t|$.
	Since $\left.\frac{d}{dt}h_t\right|_{t=0}=hz$, differentiation gives
	\[
	\left.\frac{d}{dt}
	\log\bigl(h_t^{1-q}\det Q_{h_t}\bigr)\right|_{t=0}
	=(1-q)z+\tr(Q_h^{-1}Q_{hz})
	=\mathscr L_hz+(n-q)z.
	\]
For smooth $\xi,z$, integration by parts using the vanishing
divergence of $(\det Q_h)Q_h^{-1}$, as in the proof of
Lemma~\ref{ac:weighted-variation}, gives
	\begin{equation}\label{gg:linearized-energy}
		-\int_{\Sn}\xi\,\mathscr L_hz\,h\,dS_K
		=\int_{\Sn}h^2
		\langle Q_h^{-1}\nabla_S\xi,\nabla_Sz\rangle\,dS_K.
	\end{equation}
	Thus $\mathscr L_h$ is symmetric with respect to the measure
	$h\,dS_K$. Its definition also gives $\mathscr L_h1=0$.

	Fix $0<\alpha<1$, and let $C^{2,\alpha}_G(\Sn)$ and
	$C^\alpha_G(\Sn)$ denote the spaces of $G$-invariant functions in the corresponding
	H\"older spaces. Every element of the kernel of
	$\mathscr L_h+(n-q)I$ is smooth by elliptic regularity.
If such an element $z$ is $G$-invariant, integrating
$\mathscr L_hz+(n-q)z=0$ against $h\,dS_K$ gives
$\int_{\Sn}zh\,dS_K=0$, since $n-q>0$. 
	Equations \eqref{pre:rayleigh}, \eqref{gg:assumed-gap} and
	\eqref{gg:linearized-energy} then give
	\[
	(n+\eta)\int_{\Sn}z^2h\,dS_K
	\le(n-q)\int_{\Sn}z^2h\,dS_K.
	\]
	Thus $z=0$, since $q\ge p>-\eta$.
	
	To prove surjectivity, let $v\in C^\alpha_G(\Sn)$.
	For any $w\in C^{2,\alpha}(\Sn)$ satisfying
	$\mathscr L_hw+(n-q)w=0$, let $\bar w$ be its average over
	$\overline G$, as in \eqref{pre:group-average}.
	Since $\mathscr L_h+(n-q)I$ commutes with averaging over
	$\overline G$, we have $\mathscr L_h\bar w+(n-q)\bar w=0$.
	As $\bar w$ is $G$-invariant, the preceding argument gives
	$\bar w=0$. Hence
	\[
	\int_{\Sn}vw\,h\,dS_K
	=\int_{\Sn}v\bar w\,h\,dS_K=0.
	\]
	By \eqref{gg:linearized-energy} and the elliptic Fredholm
	alternative, the equation
	\begin{equation}\label{gg:linearized-equation}
		\mathscr L_hz+(n-q)z=v
	\end{equation}
	has a solution $z\in C^{2,\alpha}(\Sn)$.
	Averaging $z$ over $\overline G$ gives a solution of
	\eqref{gg:linearized-equation} in $C^{2,\alpha}_G(\Sn)$.
	Together with injectivity, this proves that
	\[
	\mathscr L_h+(n-q)I:
	C^{2,\alpha}_G(\Sn)\longrightarrow C^\alpha_G(\Sn)
	\]
	is an isomorphism.

	At any solution $(q_0,h_0)$ of \eqref{gg:continuation-equation},
	the implicit function theorem, applied with $\log h$ as the
	unknown, gives for each $q$ near $q_0$ a unique solution $h(q)$
	near $h_0$ in $C^{2,\alpha}_G(\Sn)$, depending smoothly on $q$.

	We next prove that the set of solutions $(q,h)$ is compact in
	$[p,1]\times C^{2,\alpha}_G(\Sn)$. Let $R=\max_{\Sn}h$.
	By \eqref{pre:john-inclusions},
	\[
	(R/n)B^n\subset K\subset RB^n.
	\]
	Multiplying \eqref{gg:continuation-equation} by $h^q$ and integrating gives
	\begin{equation}\label{gg:scale-bound}
		nV(K)=\int_{\Sn}h^qf\,d\sigma.
	\end{equation}
	Since $q\in[p,1]$ and $1/n\le h/R\le1$, this identity bounds
	$R^{n-q}$ above and below by positive constants depending only on
	$n,p,f$. Since $n-q\ge n-1>0$, all solutions have common positive
	inradius and finite circumradius bounds.
	
	Suppose that $q_i\to q$ and $h_i$ are corresponding solutions.
	After passing to a subsequence, $h_i$ converges uniformly to the support
	function $h$ of a body $K\in\KG$ with the same radius bounds.
	Weak continuity of surface area measures gives
	\begin{equation}\label{gg:limit-area-measure}
		dS_K=h^{q-1}f\,d\sigma.
	\end{equation}
	The common radius bounds make $h_i$ and $h$ uniformly positive and
	uniformly Lipschitz. Thus the density in
	\eqref{gg:limit-area-measure} is strictly positive and H\"older continuous.
	The regularity theory for the classical Minkowski problem gives
	$h\in C^{2,\alpha}(\Sn)$ and $Q_h>0$; see
	\cite[Section~2.4, following (2.10)]{MilmanCentroAffine}.
Since $f$ is smooth, repeated application of elliptic regularity
to $\det Q_h=h^{q-1}f$ gives $h\in C^\infty(\Sn)$.
	
The densities $h_i^{q_i-1}f$ are uniformly Lipschitz and converge
uniformly, hence
\begin{equation}\label{gg:area-density-convergence}
	h_i^{q_i-1}f\longrightarrow h^{q-1}f
	\quad\hbox{in }C^\alpha(\Sn).
\end{equation}
Consider the map $\varphi\mapsto\det Q_\varphi$ from
$C^{2,\alpha}_G(\Sn)$ to $C^\alpha_G(\Sn)$.
Its derivative at $h$ in the direction $w$ is
\[
\left.\frac d{dt}\det Q_{h+tw}\right|_{t=0}
=(\det Q_h)\left[
\mathscr L_h\left(\frac wh\right)+(n-1)\frac wh
\right].
\]
Since $h$ and $\det Q_h$ are smooth and positive, the linear
isomorphism established after \eqref{gg:linearized-equation},
applied with $q=1$, shows that this derivative is invertible.
The inverse function theorem and
\eqref{gg:area-density-convergence} give, for all sufficiently
large $i$, invariant support functions $\widetilde h_i$ satisfying
$\det Q_{\widetilde h_i}=h_i^{q_i-1}f$ and
$\widetilde h_i\to h$ in $C^{2,\alpha}(\Sn)$.
By the classical Minkowski uniqueness theorem
\cite[Theorem~8.1.1]{Schneider}, the bodies with support functions
$h_i$ and $\widetilde h_i$ are translates.
Both have centroid at the origin, so $h_i=\widetilde h_i$,
proving the required compactness.
	
	At $q=1$, the classical Minkowski theorem
	\cite[Theorems~8.1.1 and~8.2.2]{Schneider} gives a solution
	unique up to translation, since $\int_{\Sn}vf(v)\,d\sigma(v)$
	is fixed by $G$ and hence zero.
	Placing its centroid at the origin yields the unique
	$G$-invariant solution.
	
	If \eqref{gg:continuation-equation} has exactly one solution
	at $q_0\in[p,1]$, the implicit function theorem gives solutions
	for nearby parameters. Any additional solutions with parameters
	tending to $q_0$ would, by compactness, converge along a subsequence
	to that solution, contradicting local uniqueness.
	If $q_i\to q_0$ and each $q_i$ admits exactly one solution,
	compactness gives a solution at $q_0$.
	Two distinct solutions there would give two distinct solutions
	at $q_i$ for large $i$ by the implicit function theorem,
	a contradiction.
	Thus the parameters with exactly one solution form a relatively
	open and closed subset of $[p,1]$. Since it contains $1$ and
	the interval is connected, it is the whole interval.
	
	Now let $K\in\KG$ be smooth with positive Gauss curvature,
	and set $\mu=S_pK$.
	Lemma~\ref{gg:variational-existence} gives a maximizer $M$
	of $J_{\mu,p}$ and $t>0$ such that $S_p(tM)=S_pK$.
	The regularity argument following \eqref{gg:limit-area-measure}
	and the uniqueness proved above give $tM=K$. Since $J_{\mu,p}$ is invariant under dilation, $K$ is also
	a maximizer. Formula \eqref{tp:functional-ratio} therefore
	gives \eqref{gg:mixed} for every $L\in\KG$.

	Every $G$-invariant convex body is a Hausdorff limit of smooth
	$G$-invariant convex bodies with positive Gauss curvature; the
	regularization in \cite[Theorem~3.4.1]{Schneider} commutes with
	orthogonal transformations, and adding a small Euclidean ball
	ensures positive Gauss curvature.
	With $L$ fixed, weak continuity of surface area measures and
	uniform convergence of the positive support functions give
	\eqref{gg:mixed} for arbitrary $K,L\in\KG$.
	
Suppose that equality holds in \eqref{gg:mixed}.
By homogeneity, we may assume $V(K)=V(L)=1$.
	Choose $p'$ with $-\eta<p'<p$. Jensen's inequality and
	\eqref{gg:mixed} at $p'$ give
	\begin{equation}\label{gg:equality-chain}
		1=\int_{\Sn}(h_L/h_K)^p\,d\bar V_K
		\le\left(\int_{\Sn}(h_L/h_K)^{p'}\,d\bar V_K\right)^{p/p'}
		\le1.
	\end{equation}
	Since $0<p/p'<1$, equality in Jensen's inequality forces
	$h_L/h_K=1$ almost everywhere with respect to $\bar V_K$,
	and hence on $\supp S_K$ by continuity.
	Thus $V_1(K,L)=V(K)=V(L)=1$.
	The equality case of Minkowski's first inequality
	\cite[Theorem~7.2.1]{Schneider} shows that $K$ and $L$ are homothetic.
	Their equal volumes and centroids at the origin give $K=L$.
	Conversely, positive dilates give equality in \eqref{gg:mixed}.
	
	For fixed $K,L$, the ratio $h_L/h_K$ is bounded above and below by
	positive constants. Letting $p\downarrow-\eta$ in \eqref{gg:mixed}
	therefore proves the inequality at the left endpoint.
\end{proof}

Theorem~\ref{gg:gap} and Proposition~\ref{gg:globalization} give
$\varepsilon(G)\ge\beta_n$ for every irreducible $G\le O(n)$.
Together with Proposition~\ref{pre:reducible}, this proves the
equivalence in Theorem~\ref{intro:uniform} and the lower bound in
Theorem~\ref{intro:dimension-bound}.

\section{The optimal threshold and uniqueness}
\label{tp:sec-threshold}

Throughout this section, $G\le O(n)$ is irreducible.

\begin{proof}[Proof of Theorems~\ref{intro:uniform} and~\ref{tp:threshold}]
	Suppose that $q<p<0$ and \eqref{intro:mixed} holds at $q$ for
	all $K,L\in\KG$. Jensen's inequality with exponent
	$p/q\in(0,1)$ gives
	\begin{equation}\label{tp:exponent-monotonicity}
		I_p(K,L)
		\le I_q(K,L)^{p/q}
		\le\left(\frac{V(L)}{V(K)}\right)^{p/n}.
	\end{equation}
	By the definition \eqref{intro:threshold}, this proves
	\eqref{intro:mixed} for every $-\varepsilon(G)<p<0$.
	If $\varepsilon(G)<\infty$, let $p\downarrow-\varepsilon(G)$.
	For fixed $K,L$, the ratio $h_L/h_K$ is bounded above and below
	by positive constants, so passage to the limit proves the
	endpoint assertion of Theorem~\ref{intro:uniform}.
	
	Fix $-\varepsilon(G)<p<0$ and choose
$q\in(-\varepsilon(G),p)$. Suppose equality holds in
\eqref{intro:mixed}, and normalize $V(K)=V(L)=1$.
Equality then holds throughout \eqref{tp:exponent-monotonicity}.
The equality argument following \eqref{gg:equality-chain}
in the proof of Proposition~\ref{gg:globalization} gives $K=L$.
Conversely, positive dilates give equality.
This completes the proof of Theorem~\ref{intro:uniform}.
	
	For Theorem~\ref{tp:threshold}\textup{(i)}, fix
	$-\varepsilon(G)<p<0$ and suppose that $S_pK=S_pL=\mu$
	for $K,L\in\KG$. Put $r=V(L)/V(K)$. By
	\eqref{intro:Sp} and \eqref{intro:cone-volume},
	\[
	I_p(K,L)
	=\frac{1}{nV(K)}\int_{\Sn}h_L^p\,d\mu
	=r.
	\]
	Hence \eqref{intro:mixed} gives $r\le r^{p/n}$, so $r\le1$.
	Interchanging $K$ and $L$ yields $r=1$.
	Equality therefore holds in \eqref{intro:mixed}, and its
	equality case, together with the equal volumes, gives $K=L$.
	Existence follows from Lemma~\ref{gg:variational-existence}.

For Theorem~\ref{tp:threshold}\textup{(ii)}, fix
$p<-\varepsilon(G)$. By the definition \eqref{intro:threshold},
there exist $K,L\in\KG$ for which \eqref{intro:mixed} fails.
With $L$ fixed, continuity under Hausdorff convergence and
the invariant smooth approximation used in the proof of
Proposition~\ref{gg:globalization} allow us to assume that
$K$ is smooth with positive Gauss curvature.

	Set $\mu=S_pK$. Then $\mu$ has a strictly positive $C^\infty$
	density, and \eqref{tp:functional-ratio} gives
	$J_{\mu,p}(L)>J_{\mu,p}(K)$.
	By Lemma~\ref{gg:variational-existence} and the dilation
	invariance of $J_{\mu,p}$, a maximizer $M$ may be rescaled
	so that $S_pM=\mu$ while remaining a maximizer. Since
	\[
	J_{\mu,p}(M)\ge J_{\mu,p}(L)>J_{\mu,p}(K),
	\]
	we have $M\ne K$.
	Since $M\in\Koo$, the regularity theorem
	\cite[Theorem~1.1(iv)]{BianchiBoroczkyColesantiSmooth}, followed
	by elliptic bootstrapping, shows that $M$ is also smooth with
	positive Gauss curvature.
\end{proof}

Finally, we prove that $\varepsilon(G)=+\infty$ if and only if
$\overline G$ acts transitively on $\Sn$.
If $\varepsilon(G)=+\infty$, fix $L\in\KG$ and rescale it so
that $V(L)=V(B^n)$. Since $\bar V_{B^n}=\sigma_0$, taking
$K=B^n$ in \eqref{intro:mixed} gives
\[
\left(\int_{\Sn}h_L^p\,d\sigma_0\right)^{1/p}\ge1
\qquad(p<0).
\]
As $p\to-\infty$, the left-hand side tends to $\min_{\Sn}h_L$.
Thus $B^n\subset L$, and equality of volumes implies $L=B^n$.
Conversely, if every $G$-invariant convex body is a ball centered
at the origin, \eqref{intro:mixed} is an equality for every $p<0$.
By \cite[Proposition~7.4]{ShanGroup}, all $G$-invariant convex
bodies are balls centered at the origin if and only if
$\overline G$ acts transitively on $\Sn$.

\begin{remark}
	Since $\mathbb R^1$ has no nonzero proper linear subspaces,
	both subgroups of $O(1)$ are irreducible.
	For $p<0$, Jensen's inequality gives the reverse of
	\eqref{intro:mixed} for intervals in $\mathcal K_o^1$,
	with equality only for positive dilates. Hence
	\[
	\varepsilon(\{1\})=0,\qquad
	\varepsilon(\{\pm1\})=+\infty.
	\]
	For $p<0$, the $L_p$ Minkowski problem with prescribed masses
	$a,b>0$ at $-1$ and $1$, respectively, has the unique solution
	$K=[-a^{1/(1-p)},b^{1/(1-p)}]$.
\end{remark}

\begin{comment}
Finally, we record the converse implication from uniqueness to
the $L_p$ Minkowski inequality for use in the next section.

\begin{lemma}\label{tp:uniqueness-implies-mixed}
	Fix $p<0$. Suppose that, for every nonzero finite $G$-invariant
	Borel measure $\mu$ on $\Sn$, the equation $S_pK=\mu$ has exactly
	one solution in $\KG$. Then \eqref{intro:mixed} holds for all
	$K,L\in\KG$.
\end{lemma}

\begin{proof}
	Fix $K\in\KG$ and set $\mu=S_pK$. By
	Lemma~\ref{gg:variational-existence}, a maximizer of $J_{\mu,p}$
	can be rescaled to solve the same equation as $K$. Uniqueness
	identifies this rescaled maximizer with $K$.
	Since $J_{\mu,p}$ is invariant under dilation,
	$J_{\mu,p}(L)\le J_{\mu,p}(K)$ for every $L\in\KG$.
	Formula \eqref{tp:functional-ratio} now gives \eqref{intro:mixed}.
\end{proof}
\end{comment}

\section{The exact thresholds in the plane}
\label{tp:sec-plane}

Let $C_m$ be the cyclic group generated by rotation through
$2\pi/m$, and let $D_m$ be the dihedral group generated by
$C_m$ and a reflection. Thus $D_m$ has order $2m$.

\begin{theorem}\label{tp:planar-threshold}
	Let $m\ge3$ be an integer and let $G$ be either $C_m$ or $D_m$.
	Then
	\begin{equation}\label{tp:planar-exact}
		\varepsilon(G)
		=\frac{2\cos(\pi/m)}{1-\cos(\pi/m)}=:a_m.
	\end{equation}
	For $-a_m\le p<0$, every nonzero finite $G$-invariant
	Borel measure $\mu$ on $S^1$ admits exactly one
	$K\in\KG$ satisfying $S_pK=\mu$.
	Moreover, there exists a nonzero finite discrete
	$G$-invariant measure $\mu_0$ on $S^1$ such that, for every
	$p<-a_m$, the equation $S_pK=\mu_0$ has at least three
	distinct solutions in $\KG$.
\end{theorem}

For strictly positive continuous functions $f,g$ on a compact
space $X$, define Hilbert's projective distance by
\[
d(f,g)=\log\max_X\frac fg-\log\min_X\frac fg.
\]
It is invariant under positive rescaling of either function
and vanishes exactly when $f$ and $g$ are proportional.
The following contraction estimate for positive integral
operators will be used to prove uniqueness, including at the
endpoint; compare \cite{Birkhoff1957,Bushell}.

\begin{lemma}\label{tp:projective-estimate}
	Let $X$ be compact, let $\eta$ be a nonzero finite positive
	Borel measure on $X$, and let
	\[
	Af(x)=\int_X k(x,y)f(y)\,d\eta(y),
	\]
	where $k$ is continuous on $X\times X$ and
	$0<k_-\leq k\leq k_+$.
	Put $c=k_-/k_+$. Then
	\begin{equation}\label{tp:tanh-contraction}
		\tanh\frac{d(Af,Ag)}4
		\leq\frac{1-c}{1+c}\tanh\frac{d(f,g)}4
	\end{equation}
	for all positive continuous $f,g$.
\end{lemma}

\begin{proof}
	If $f/g$ is constant, the assertion is immediate. Otherwise
	put $b=\min_X(f/g)$, $B=\max_X(f/g)$, $r=B/b>1$, and
	\[
	u=f-bg,\qquad v=Bg-f.
	\]
	These functions are nonnegative, and
	\[
	f=\frac{Bu+bv}{B-b},\qquad
	g=\frac{u+v}{B-b}.
	\]
	If $Au$ or $Av$ vanishes identically, $Af/Ag$ is constant.
	Otherwise $Au$ and $Av$ are strictly positive.  Put $t=Au/Av$ and $\kappa=c^{-2}$. The bounds
	$k_-\leq k\leq k_+$ give
	\[
	\frac{t(x)}{t(y)}
	=\frac{Au(x)}{Au(y)}\frac{Av(y)}{Av(x)}
	\leq c^{-2}=\kappa
	\qquad(x,y\in X).
	\]
	Let $s=\min_Xt>0$, so that $\max_Xt\leq\kappa s$.
	Since $Af/Ag=b(rt+1)/(t+1)$ increases with $t$,
	\begin{align*}
		\exp d(Af,Ag)
		&\leq\frac{(r\kappa s+1)(s+1)}
		{(\kappa s+1)(rs+1)}\\
		&=1+\frac{(r-1)(\kappa-1)}
		{r\kappa s+r+\kappa+s^{-1}}\\
		&\leq\left(\frac{\sqrt{r\kappa}+1}
		{\sqrt r+\sqrt\kappa}\right)^2,
	\end{align*}
	where the last step uses $r\kappa s+s^{-1}\geq2\sqrt{r\kappa}$.
	Applying the increasing function
	$z\mapsto\tanh(\frac14\log z)=(\sqrt z-1)/(\sqrt z+1)$ yields
	\[
	\tanh\frac{d(Af,Ag)}4
	\leq
	\frac{\sqrt\kappa-1}{\sqrt\kappa+1}
	\frac{\sqrt r-1}{\sqrt r+1}.
	\]
	Since $\sqrt\kappa=c^{-1}$ and $\log r=d(f,g)$,
	this is \eqref{tp:tanh-contraction}.

\end{proof}

\begin{proof}[Proof of Theorem~\ref{tp:planar-threshold}]
	Put
	\begin{equation}\label{tp:planar-constants}
		T=\frac{2\pi}{m},\qquad
		c=\cos\frac\pi m,\qquad
		\tau=\frac{1-c}{1+c}.
	\end{equation}
	Thus $a_m=\tau^{-1}-1$.
	Fix $G=C_m$ or $D_m$, $-a_m\leq p<0$, and a nonzero finite
	$G$-invariant Borel measure $\mu$ on $S^1$.
	Since $m\geq3$, the group $G$ is irreducible, so existence
	follows from Lemma~\ref{gg:variational-existence}.
	We prove uniqueness.
	
	Identify $S^1$ with $\mathbb R/(2\pi\mathbb Z)$, let
	$\pi_T:S^1\to\mathbb R/(T\mathbb Z)$ be the quotient map,
	and put $\bar\mu=m^{-1}(\pi_T)_\#\mu$.
	Every $G$-invariant support function $h=h_K$ is positive
	and $T$-periodic.
	In the plane, $S_K=h''+h$ in the sense of distributions; see
	\cite[Section~8.3.1]{Schneider}. Thus $S_pK=\mu$ becomes
	\begin{equation}\label{tp:planar-distribution}
		h''+h=h^{p-1}\bar\mu
	\end{equation}
	on $\mathbb R/(T\mathbb Z)$.
	
The $T$-periodic Green function for $d^2/d\theta^2+1$ is
\begin{equation}\label{tp:green-kernel}
	k(t)=\frac{\cos(t-T/2)}{2\sin(T/2)},
	\qquad 0\leq t\leq T,
\end{equation}
extended periodically. Indeed, $k''+k=0$ on $(0,T)$,
$k(0)=k(T)$, and $k'(0^+)-k'(T^-)=1$. Hence
$k''+k=\delta_0$ in the sense of distributions on
$\mathbb R/(T\mathbb Z)$, where $\delta_0$ is the unit
point mass at $0$.
Since $T<2\pi$, the equation $w''+w=0$ has no nonzero
$T$-periodic solution. Thus \eqref{tp:planar-distribution}
is equivalent to
\begin{equation}\label{tp:green-equation}
	\begin{aligned}
		h(\theta)&=A(h^{p-1})(\theta),\\
		Af(\theta)&=\int_{\mathbb R/(T\mathbb Z)}
		k(\theta-s)f(s)\,d\bar\mu(s).
	\end{aligned}
\end{equation}
Since $T/2=\pi/m$ and $c=\cos(\pi/m)$, the kernel satisfies
\[
0<\frac{c}{2\sin(\pi/m)}
\leq k(t)\leq\frac{1}{2\sin(\pi/m)}
\qquad(t\in\mathbb R).
\]
	
	Let $h,g$ be the support functions of two solutions in $\KG$.
	Put $\alpha=1-p$ and $D=d(h,g)$. Then $1<\alpha\leq\tau^{-1}$
	and $d(h^{p-1},g^{p-1})=\alpha D$.
	If $D>0$, Lemma~\ref{tp:projective-estimate} and
	\eqref{tp:green-equation} give
	\[
	\tanh\frac D4
	\leq\tau\tanh\frac{\alpha D}4
	<\tau\alpha\tanh\frac D4
	\leq\tanh\frac D4,
	\]
	a contradiction. The strict inequality follows from
	$\tanh(\alpha s)<\alpha\tanh s$ for $s>0$ and $\alpha>1$.
	Therefore $h=bg$ for some $b>0$, and
	\eqref{tp:green-equation} yields $b=b^{p-1}$, hence $b=1$.
		If $\varepsilon(G)<a_m$, Theorem~\ref{tp:threshold}\textup{(ii)}
	would give nonuniqueness at $p=-a_m$, a contradiction.
	Hence $\varepsilon(C_m),\varepsilon(D_m)\geq a_m$.
	
	To prove the reverse inequalities and the multiplicity statement,
	fix $p<-a_m$. With $c,\tau$ as in \eqref{tp:planar-constants}, put
	\[
	u_j=(\cos(j\pi/m),\sin(j\pi/m)),\qquad 0\leq j<2m.
	\]
	For $|t|<\tau$, put $h_j=1+(-1)^jt$ and define
	\[
	P_t=\bigcap_{j=0}^{2m-1}
	\{x\in\mathbb R^2:\langle x,u_j\rangle\le h_j\}.
	\]
	Since $c(1+|t|)<1-|t|$, for each $j$ we have
	\[
	\langle h_ju_j,u_j\rangle=h_j,\qquad
	\langle h_ju_j,u_i\rangle<h_i\quad(i\ne j).
	\]
	Thus every $u_j$ is the outer normal of an edge of $P_t$,
	with support number $h_j$.
	Taking indices modulo $2m$, the edge with normal $u_j$ has length
	\begin{equation}\label{tp:alternating-lengths}
		\ell_j
		=\frac{h_{j-1}+h_{j+1}-2ch_j}{\sin(\pi/m)}
		=\frac{2(1+c)}{\sin(\pi/m)}\bigl(\tau-(-1)^jt\bigr)>0.
	\end{equation}
	Rotation by $2\pi/m$ and reflection in the $x_1$-axis send
	$u_j$ to $u_{j+2}$ and $u_{-j}$, respectively.
	Since $h_{j+2}=h_{-j}=h_j$, both transformations preserve
	$P_t$, so $P_t$ is $D_m$-invariant.
	By \eqref{intro:Sp} and \eqref{tp:alternating-lengths},
	the mass of $S_pP_t$ at $u_j$ is $h_j^{1-p}\ell_j$,
	which equals $M_+(t)$ for even $j$ and $M_-(t)$ for odd $j$, where
	\[
	M_\pm(t)
	=\frac{2(1+c)}{\sin(\pi/m)}(1\pm t)^{1-p}(\tau\mp t).
	\]
	All $2m$ masses are equal precisely when
	\begin{equation}\label{tp:alternating-ratio}
		R(t):=\frac{M_+(t)}{M_-(t)}
		=\left(\frac{1+t}{1-t}\right)^{1-p}
		\frac{\tau-t}{\tau+t}=1.
	\end{equation}
	We have $R(0)=1$ and
	\[
	(\log R)'(0)=2(1-p-\tau^{-1})>0,
	\]
	whereas $\log R(t)\to-\infty$ as $t\uparrow\tau$.
	The intermediate value theorem therefore gives a solution
	$t_*\in(0,\tau)$ of \eqref{tp:alternating-ratio}.
	Since $R(-t)=R(t)^{-1}$, for $t=0,t_*,-t_*$ we have
	\[
	S_pP_t=M_+(t)\mu_0,\qquad
	\mu_0=\sum_{j=0}^{2m-1}\delta_{u_j},
	\]
	where $\delta_u$ denotes the unit point mass at $u$.
	By \eqref{pre:scaling}, rescaling each of these polygons by
	$M_+(t)^{-1/(2-p)}$ gives a solution of $S_pK=\mu_0$.
	These three solutions are distinct because dilation preserves
	the ratio
	\[
	\frac{h_{P_t}(u_0)}{h_{P_t}(u_1)}
	=\frac{1+t}{1-t},
	\]
	which takes different values at $t=0,t_*,-t_*$.
	
	If $\varepsilon(G)>a_m$, choose
	$-\varepsilon(G)<p<-a_m$.
	The three solutions of $S_pK=\mu_0$ obtained above contradict
	Theorem~\ref{tp:threshold}\textup{(i)}.
	Hence $\varepsilon(G)\le a_m$, which, together with the lower
	bound already proved, gives \eqref{tp:planar-exact}.
\end{proof}

These values determine the threshold for every subgroup
$G\le O(2)$. By Section~\ref{sec:preliminaries},
$\varepsilon(G)=\varepsilon(\overline G)$.
The closed subgroup $\overline G\cap SO(2)$ is either finite
or all of $SO(2)$, and has index at most two in $\overline G$.
Thus $\overline G$ is either finite or contains $SO(2)$.
In the latter case the $G$-invariant bodies are disks centered
at the origin, and the threshold is $+\infty$.
Every finite subgroup is conjugate to a cyclic or dihedral group,
and conjugation does not change $\varepsilon(G)$.
Up to conjugacy, the groups $C_m,D_m$ with $m\geq3$ are precisely
the irreducible finite ones; the remaining finite groups are reducible
and have threshold zero by Proposition~\ref{pre:reducible}.
Since $a_m\ge a_3=2$ for $m\ge3$, the definition
\eqref{intro:delta} gives
\begin{equation}\label{tp:delta-two}
	\delta_2=2,\qquad \varepsilon(C_3)=\varepsilon(D_3)=2.
\end{equation}

\section{An upper bound in every dimension}
\label{tp:sec-upper-bound}

The planar value $\delta_2=2$ also bounds $\delta_n$ from above
in every higher dimension. We prove this using a variation
of the regular permutohedron.

\begin{theorem}\label{tp:upper-two}
	Let $n\geq2$, and let the permutation group $S_{n+1}$ act
	on $\R^{n+1}$ by permuting coordinates. Set
	\[
	E=\left\{x\in\R^{n+1}:\sum_{i=1}^{n+1}x_i=0\right\}.
	\]
	The restricted group $S_{n+1}|_E$ is irreducible, and
	\[
	\varepsilon(S_{n+1}|_E)\leq2.
	\]
	More precisely, for every $p<-2$, there exist
	$S_{n+1}|_E$-invariant polytopes $K,L\subset E$ satisfying
	\[
	V(K)=V(L)>0,\qquad I_p(K,L)>1,
	\]
	so that \eqref{intro:mixed} fails for $K,L$.
	Consequently, $\delta_n\leq2$.
\end{theorem}

\begin{proof}
	All volumes in this proof are Euclidean volumes in the corresponding
	affine subspaces. Let $e_1,\ldots,e_{n+1}$ be the standard coordinate
	vectors. To prove irreducibility, let $W\subset E$ be a nonzero
	invariant subspace and choose $0\ne x\in W$.
	Since the coordinates of $x$ sum to zero, some $x_i\ne x_j$.
	Since $W$ is invariant under the coordinate transposition $(i\,j)$,
	\(
	x-(i\,j)x=(x_i-x_j)(e_i-e_j)\in W.
	\)
	Thus $W$ contains $e_i-e_j$ and all its coordinate permutations.
	These vectors span $E$, so $W=E$.
	
	Define $a,b\in E$ by
	\[
	a_i=\frac{n+2-2i}{2},\qquad
	b_i=3\left(a_i^2-\frac1{n+1}\sum_{j=1}^{n+1}a_j^2\right),
	\qquad 1\le i\le n+1,
	\]
	and set
	\begin{equation}\label{tp:permutohedron-path}
		P_t=\operatorname{conv}\{g(a+tb):g\in S_{n+1}\}.
	\end{equation}
	For sufficiently small $|t|$, the coordinates of $a+tb$ are strictly
	decreasing. Thus $P_t$ is a full-dimensional invariant polytope in
	$E$ containing the origin in its interior.
	By \cite[Propositions~2.5--2.6]{Postnikov}, its facets are indexed
	by the nonempty proper subsets $I\subset\{1,\ldots,n+1\}$.
	For $|I|=k$, the outer unit normal $u_I$ and support number
	$h_I(t)=h_{P_t}(u_I)$ are
	\[
	u_I=\frac{\mathbf1_I-\frac{k}{n+1}\mathbf1}
	{\sqrt{k(n+1-k)/(n+1)}},
	\qquad
	h_I(t)=\frac{\sum_{i=1}^k(a_i+tb_i)}
	{\sqrt{k(n+1-k)/(n+1)}}.
	\]
	Here $\mathbf1_I=\sum_{i\in I}e_i$ and
	$\mathbf1=(1,\ldots,1)\in\R^{n+1}$.
	Direct summation gives
	\[
	\sum_{i=1}^k a_i=\frac{k(n+1-k)}2,
	\qquad
	\sum_{i=1}^k b_i=\frac{k(n+1-k)(n+1-2k)}2.
	\]
	Define $f$ on these facet normals by $f(u_I)=n+1-2|I|$. Then
	\begin{equation}\label{tp:permutohedron-support}
		h_I(t)=h_I(0)\bigl(1+tf(u_I)\bigr).
	\end{equation}

	Let $A_I(t)$ denote the area of the facet with normal $u_I$.
	After permuting coordinates, this facet is the Cartesian product
	of the convex hulls of all coordinate permutations of
	\[
	(a_1+tb_1,\ldots,a_k+tb_k),\qquad
	(a_{k+1}+tb_{k+1},\ldots,a_{n+1}+tb_{n+1}).
	\]
	Thus $A_I(t)$ is the product of the $(k-1)$- and
	$(n-k)$-dimensional volumes of these two polytopes.
	
	Choose either $J=\{1,\ldots,k\}$ or $J=\{k+1,\ldots,n+1\}$.
	Let $d=|J|$, and let $v(t)$ be the $(d-1)$-dimensional volume
	of the corresponding polytope.
	For strictly decreasing coordinates, this volume is polynomial
	in those coordinates \cite[Theorem~3.1]{Postnikov}.
	Put
	\[
	\bar a=\frac1d\sum_{i\in J}a_i,\qquad
	\bar b=\frac1d\sum_{i\in J}b_i,\qquad
	\widetilde a_i=a_i-\bar a\quad(i\in J).
	\]
	Subtracting $\bar a+t\bar b$ from each coordinate only translates
	the polytope, so it leaves $v(t)$ unchanged.
	The resulting coordinates satisfy
	\[
	\widetilde a_i+t(b_i-\bar b)
	=(1+6\bar a t)\widetilde a_i
	+3t\left(\widetilde a_i^2
	-\frac1d\sum_{j\in J}\widetilde a_j^2\right).
	\]
	
The centered coordinates $\widetilde a_i$ are symmetric about zero.
	The perturbation $6\bar a t\,\widetilde a_i$ scales the polytope
	by $1+6\bar a t$, so its volume derivative at zero is
	$6\bar a(d-1)v(0)$.
	For the second perturbation alone, reversing the coordinate
	order changes each $\widetilde a_i$ to its negative and leaves
	the squared terms unchanged.
	Reflection through the origin therefore maps the polytope
	at $t$ onto the one at $-t$.
	The volume under this perturbation is even in $t$, so its
	derivative at zero vanishes.
	Since volume is differentiable in the generating coordinates,
	these two contributions to the derivative add, giving
	\[
	\frac{v'(0)}{v(0)}=6\bar a(d-1).
	\]
	For $d=1$, we use the convention $v(t)=1$, and the same formula holds.

The means of $a_1,\ldots,a_k$ and $a_{k+1},\ldots,a_{n+1}$
are $(n+1-k)/2$ and $-k/2$, respectively.
Differentiating the product of the two volumes gives
	\begin{equation}\label{tp:permutohedron-area}
		\frac{A_I'(0)}{A_I(0)}
		=3(n+1-k)(k-1)-3k(n-k)
		=-3(n+1-2k)=-3f(u_I).
	\end{equation}
	
	By \eqref{intro:cone-volume}, $\bar V_{P_0}$ is supported on the
	normals $u_I$, with mass $h_I(0)A_I(0)/(nV(P_0))$ at $u_I$.
	Since $a_{n+2-i}=-a_i$, the body $P_0$ is origin-symmetric.
	Complementary subsets give opposite normals with equal
	cone-volume masses and opposite values of $f$. Therefore
	\begin{equation}\label{tp:permutohedron-moments}
		\int f\,d\bar V_{P_0}=0,\qquad
		\sigma_f^2:=\int f^2\,d\bar V_{P_0}>0.
	\end{equation}
	The strict positivity follows from $f(u_I)=n-1>0$ and the
	positive mass at $u_I$ when $|I|=1$.
	
	Along the path \eqref{tp:permutohedron-path}, the rearrangement
	inequality shows that, for each unit vector $u\in E$, a permutation
	maximizing $\langle u,g(a+tb)\rangle$ can be chosen independently
	of $t$. Hence $h_{P_t}$ is affine in $t$, and the first-variation
	formula \eqref{pre:wulff-variation} gives
	\[
	\frac d{dt}V(P_t)=\sum_I A_I(t)h_I'(t).
	\]
	Using
	\eqref{tp:permutohedron-support}--\eqref{tp:permutohedron-moments},
	we obtain
	\begin{align*}
		\left.\frac d{dt}V(P_t)\right|_{t=0}
		&=nV(P_0)\int f\,d\bar V_{P_0}=0,\\
		\left.\frac{d^2}{dt^2}V(P_t)\right|_{t=0}
		&=\sum_I A_I'(0)h_I'(0)\\
		&=-3\sum_I h_I(0)A_I(0)f(u_I)^2
		=-3nV(P_0)\sigma_f^2.
	\end{align*}
Since $V(P_t)$ is polynomial in $t$ near zero, the preceding
derivatives give
\[
\frac{V(P_t)}{V(P_0)}
=1-\frac{3n}{2}\sigma_f^2t^2+O(t^3).
\]
Set
\[
L_t=\left(\frac{V(P_0)}{V(P_t)}\right)^{1/n}P_t,
\]
so that $V(L_t)=V(P_0)$.
By \eqref{tp:permutohedron-support} and
\eqref{tp:permutohedron-moments},
\begin{align}
	I_p(P_0,L_t)
	&=\left(\frac{V(P_t)}{V(P_0)}\right)^{-p/n}
	\int(1+tf)^p\,d\bar V_{P_0}\notag\\
	&=\left(1+\frac{3p}{2}\sigma_f^2t^2+O(t^3)\right)
	\left(1+\frac{p(p-1)}2\sigma_f^2t^2+O(t^3)\right)
	\notag\\
	&=1+\frac{p(p+2)}2\sigma_f^2t^2+O(t^3).
	\label{tp:permutohedron-second-variation}
\end{align}
	For $p<-2$, the quadratic coefficient is positive.
	Thus, for sufficiently small nonzero $t$, the invariant polytopes
	$K=P_0$ and $L=L_t$ have equal volume and satisfy $I_p(K,L)>1$.
	They therefore violate \eqref{intro:mixed}, proving the theorem.
\end{proof}

The proof of Theorem~\ref{tp:threshold}\textup{(ii)}
gives the following corollary.

\begin{corollary}\label{tp:all-dimensional-multiplicity}
	For every $n\geq2$ and $p<-2$, there is a strictly positive
	$C^\infty$ $S_{n+1}|_E$-invariant density on the unit
	sphere of $E$ for which the
	$L_p$ Minkowski problem has at least two distinct
	$S_{n+1}|_E$-invariant solutions.
\end{corollary}

The lower bound obtained from Theorem~\ref{gg:gap} and
Proposition~\ref{gg:globalization}, the planar identity
\eqref{tp:delta-two}, and Theorem~\ref{tp:upper-two} prove
Theorem~\ref{intro:dimension-bound}.
The quadratic term in \eqref{tp:permutohedron-second-variation}
vanishes at $p=-2$. We conjecture that the upper bound is sharp
in every dimension.

\begin{conjecture}\label{tp:delta-two-conjecture}
	For every $n\ge3$, $\delta_n=2$.
\end{conjecture}

\section*{Use of generative AI}

During the preparation of this work, the author used
ChatGPT to help adapt the moment-coordinate argument
in \cite{OpenAILogBM} to the present setting and to
check the manuscript.
After using this tool, the author reviewed and edited
the content as needed and takes full responsibility
for the content of the published article.

\section*{Acknowledgements}

The author would like to thank Professor Wenchuan Hu
for his valuable comments and suggestions.


\begin{thebibliography}{99}

	
	\bibitem{AndrewsClassification}
	B.~Andrews,
	\emph{Classification of limiting shapes for isotropic curve flows},
	J. Amer. Math. Soc. \textbf{16} (2003), 443--459.
	
	
	\bibitem{Bebendorf}
	M.~Bebendorf,
	\emph{A note on the Poincar\'e inequality for convex domains},
	Z. Anal. Anwend. \textbf{22} (2003), 751--756.
	
	\bibitem{BermanBerndtsson}
	R.J.~Berman, B.~Berndtsson,
	\emph{Real Monge--Amp\`ere equations and K\"ahler--Ricci solitons
		on toric log Fano varieties},
	Ann. Fac. Sci. Toulouse Math. (6) \textbf{22} (2013), 649--711.
	
	\bibitem{BianchiBoroczkyColesantiSmooth}
	G.~Bianchi, K.J.~B\"or\"oczky, A.~Colesanti,
	\emph{Smoothness in the $L_p$ Minkowski problem for $p<1$},
	J. Geom. Anal. \textbf{30} (2020), 680--705.
	
	\bibitem{BianchiBoroczkyColesantiYang}
	G.~Bianchi, K.J.~B\"or\"oczky, A.~Colesanti, D.~Yang,
	\emph{The $L_p$-Minkowski problem for $-n<p<1$},
	Adv. Math. \textbf{341} (2019), 493--535.
	
	\bibitem{Birkhoff1957}
	G.~Birkhoff,
	\emph{Extensions of Jentzsch's theorem},
	Trans. Amer. Math. Soc. \textbf{85} (1957), 219--227.
	
	\bibitem{BoroczkySurvey}
	K.J.~B\"or\"oczky,
	\emph{The logarithmic Minkowski conjecture and the $L_p$-Minkowski problem},
	in \emph{Harmonic Analysis and Convexity}
	(A.~Koldobsky, A.~Volberg, eds.), Adv. Anal. Geom., vol.~9,
	De Gruyter, Berlin, 2023, pp.~83--118.
	
	\bibitem{BoroczkyHenk}
	K.J.~B\"or\"oczky, M.~Henk,
	\emph{Cone-volume measure of general centered convex bodies},
	Adv. Math. \textbf{286} (2016), 703--721.
	
	\bibitem{BoroczkyKalantzopoulos}
	K.J.~B\"or\"oczky, P.~Kalantzopoulos,
	\emph{Log-Brunn--Minkowski inequality under symmetry},
	Trans. Amer. Math. Soc. \textbf{375} (2022), 5987--6013.
	
	\bibitem{BoroczkyKovacsMuiZhang}
	K.J.~B\"or\"oczky, \'A.~Kov\'acs, S.~Mui, G.~Zhang,
	\emph{Dual curvature density equation with group symmetry},
	J. Differential Equations \textbf{465} (2026), Paper No.~114197.
	
	\bibitem{BLYZLogBM}
	K.J.~B\"or\"oczky, E.~Lutwak, D.~Yang, G.~Zhang,
	\emph{The log-Brunn--Minkowski inequality},
	Adv. Math. \textbf{231} (2012), 1974--1997.
	
	\bibitem{BLYZLogM}
	K.J.~B\"or\"oczky, E.~Lutwak, D.~Yang, G.~Zhang,
	\emph{The logarithmic Minkowski problem},
	J. Amer. Math. Soc. \textbf{26} (2013), 831--852.
	
	\bibitem{BoroczkySaroglouUniqueness}
	K.J.~B\"or\"oczky, C.~Saroglou,
	\emph{Uniqueness when the $L_p$ curvature is close to be a constant
		for $p\in[0,1)$},
	Calc. Var. Partial Differential Equations \textbf{63} (2024),
	Paper No.~154.
	
	\bibitem{Bushell}
	P.J.~Bushell,
	\emph{Hilbert's metric and positive contraction mappings in a Banach space},
	Arch. Rational Mech. Anal. \textbf{52} (1973), 330--338.
	
	\bibitem{ChenHuangLiLiu}
	S.~Chen, Y.~Huang, Q.-R.~Li, J.~Liu,
	\emph{The $L_p$-Brunn--Minkowski inequality for $p<1$},
	Adv. Math. \textbf{368} (2020), Paper No.~107166.
	
	\bibitem{ChenLiZhuMonge}
	S.~Chen, Q.-R.~Li, G.~Zhu,
	\emph{On the $L_p$ Monge--Amp\`ere equation},
	J. Differential Equations \textbf{263} (2017), 4997--5011.
	
	\bibitem{ChengYau}
	S.-Y.~Cheng, S.-T.~Yau,
	\emph{On the regularity of the solution of the $n$-dimensional Minkowski problem},
	Comm. Pure Appl. Math. \textbf{29} (1976), 495--516.
	
	\bibitem{ChouWang}
	K.-S.~Chou, X.-J.~Wang,
	\emph{The $L_p$-Minkowski problem and the Minkowski problem in centroaffine geometry},
	Adv. Math. \textbf{205} (2006), 33--83.
	
	\bibitem{ColesantiLivshytsMarsiglietti}
	A.~Colesanti, G.V.~Livshyts, A.~Marsiglietti,
	\emph{On the stability of Brunn--Minkowski type inequalities},
	J. Funct. Anal. \textbf{273} (2017), 1120--1139.
	

	
	\bibitem{CEK}
	D.~Cordero-Erausquin, B.~Klartag,
	\emph{Moment measures},
	J. Funct. Anal. \textbf{268} (2015), 3834--3866.
	
	\bibitem{CoulhonSikora}
	T.~Coulhon, A.~Sikora,
	\emph{Gaussian heat kernel upper bounds via the Phragm\'en--Lindel\"of
		theorem},
	Proc. Lond. Math. Soc. (3) \textbf{96} (2008), 507--544.
	
	\bibitem{DuWangZhu}
	S.-Z.~Du, X.-J.~Wang, B.~Zhu,
	\emph{Limiting shape of the $L_p$-Minkowski problem},
	Trans. Amer. Math. Soc., to appear,
	\mbox{arXiv:2501.14226}.
	
	\bibitem{Fathi}
	M.~Fathi,
	\emph{Stein kernels and moment maps},
	Ann. Probab. \textbf{47} (2019), 2172--2185.
	
	\bibitem{Firey}
	W.J.~Firey,
	\emph{$p$-Means of convex bodies},
	Math. Scand. \textbf{10} (1962), 17--24.
	
	\bibitem{Folland}
	G.B.~Folland,
	\emph{A Course in Abstract Harmonic Analysis},
	2nd edition, Textbooks in Mathematics,
	CRC Press, Boca Raton, FL, 2015.
	
	\bibitem{GilbargTrudinger}
	D.~Gilbarg, N.S.~Trudinger,
	\emph{Elliptic Partial Differential Equations of Second Order},
	2nd edition, Classics in Mathematics, Springer, Berlin, 2001.
	
	\bibitem{GuangLiWang}
	Q.~Guang, Q.-R.~Li, X.-J.~Wang,
	\emph{Flow by Gauss curvature to the $L_p$ dual Minkowski problem},
	Math. Eng. \textbf{5} (2023), no.~3, Paper No.~049.
	
	\bibitem{GuangLiWangSupercritical}
	Q.~Guang, Q.-R.~Li, X.-J.~Wang,
	\emph{The $L_p$-Minkowski problem with super-critical exponents},
	J. Eur. Math. Soc. \textbf{28} (2026), 735--775.
	
	\bibitem{HaberlLutwakYangZhang}
	C.~Haberl, E.~Lutwak, D.~Yang, G.~Zhang,
	\emph{The even Orlicz Minkowski problem},
	Adv. Math. \textbf{224} (2010), 2485--2510.
	
	\bibitem{HeLiu}
	W.~He, J.~Liu,
	\emph{On the uniqueness of even $L^p$ Minkowski problem},
	(2025), \mbox{arXiv:2510.21530}.
	
	\bibitem{HeLiWangMultiple}
	Y.~He, Q.-R.~Li, X.-J.~Wang,
	\emph{Multiple solutions of the $L_p$-Minkowski problem},
	Calc. Var. Partial Differential Equations \textbf{55} (2016),
	Paper No.~117.
	
	\bibitem{HenkLinke}
	M.~Henk, E.~Linke,
	\emph{Cone-volume measures of polytopes},
	Adv. Math. \textbf{253} (2014), 50--62.
	
	\bibitem{HuangYangZhangSurvey}
	Y.~Huang, D.~Yang, G.~Zhang,
	\emph{Minkowski problems for geometric measures},
	Bull. Amer. Math. Soc. \textbf{62} (2025), 359--425.
	
	\bibitem{IvakiMilmanPinching}
	M.N.~Ivaki, E.~Milman,
	\emph{$L^p$-Minkowski problem under curvature pinching},
	Int. Math. Res. Not. (2024), no.~10, 8638--8652.
	
	\bibitem{JianLuWangNonuniqueness}
	H.~Jian, J.~Lu, X.-J.~Wang,
	\emph{Nonuniqueness of solutions to the $L_p$-Minkowski problem},
	Adv. Math. \textbf{281} (2015), 845--856.
	
	\bibitem{KlartagMoment}
	B.~Klartag,
	\emph{Logarithmically-concave moment measures I},
	in \emph{Geometric Aspects of Functional Analysis:
		Israel Seminar (GAFA) 2011--2013}
	(B.~Klartag, E.~Milman, eds.), Lecture Notes in Math., vol.~2116,
	Springer, Cham, 2014, pp.~231--260.
	
	\bibitem{KolesnikovMilmanBoundary}
	A.V.~Kolesnikov, E.~Milman,
	\emph{Poincar\'e and Brunn--Minkowski inequalities on the boundary
		of weighted Riemannian manifolds},
	Amer. J. Math. \textbf{140} (2018), 1147--1185.
	
	\bibitem{KolesnikovMilman}
	A.V.~Kolesnikov, E.~Milman,
	\emph{Local $L^p$-Brunn--Minkowski inequalities for $p<1$},
	Mem. Amer. Math. Soc. \textbf{277} (2022), no.~1360.
	
	\bibitem{LiCentroAffineMultiplicity}
	Q.-R.~Li,
	\emph{Infinitely many solutions for centro-affine Minkowski problem},
	Int. Math. Res. Not. (2019), no.~18, 5577--5596.
	
	\bibitem{LiLiuLuNonuniqueness}
	Q.-R.~Li, J.~Liu, J.~Lu,
	\emph{Nonuniqueness of solutions to the $L_p$ dual Minkowski problem},
	Int. Math. Res. Not. (2022), no.~12, 9114--9150.
	
	\bibitem{LiWanClassification}
	H.~Li, Y.~Wan,
	\emph{Classification of solutions for the planar isotropic
		$L_p$ dual Minkowski problem},
	J. Reine Angew. Math. \textbf{834} (2026), 27--56.
	
	
	\bibitem{LiuLuIsotropic}
	Y.~Liu, J.~Lu,
	\emph{Remarks on uniqueness and nonuniqueness for the
		isotropic $L_p$-Minkowski problem with $p<-n$},
	(2026),
	\mbox{arXiv:2611.22527v1}.
	
	\bibitem{LSX}
	Y.~Liu, Q.~Sun, G.~Xiong,
	\emph{The centered logarithmic Brunn--Minkowski inequality},
	(2026),
	\mbox{arXiv:2610.10152v2}.
	
	\bibitem{Lutwak}
	E.~Lutwak,
	\emph{The Brunn--Minkowski--Firey theory. I. Mixed volumes and
		the Minkowski problem},
	J. Differential Geom. \textbf{38} (1993), 131--150.
	
	\bibitem{LutwakOliker}
	E.~Lutwak, V.~Oliker,
	\emph{On the regularity of solutions to a generalization of the Minkowski problem},
	J. Differential Geom. \textbf{41} (1995), 227--246.
	
	\bibitem{LutwakYangZhangMinkowski}
	E.~Lutwak, D.~Yang, G.~Zhang,
	\emph{On the $L_p$-Minkowski problem},
	Trans. Amer. Math. Soc. \textbf{356} (2004), 4359--4370.
	
	\bibitem{MilmanIsospectral}
	E.~Milman,
	\emph{A sharp centro-affine isospectral inequality of
		Szeg\"{o}--Weinberger type and the $L^p$-Minkowski problem},
	J. Differential Geom. \textbf{127} (2024), 373--408.
	
	\bibitem{MilmanCentroAffine}
	E.~Milman,
	\emph{Centro-affine differential geometry and the log-Minkowski
		problem},
	J. Eur. Math. Soc. \textbf{27} (2025), 709--772.
	
	\bibitem{OpenAILogBM}
	OpenAI,
	{\hypersetup{urlcolor=black}%
		\href{https://github.com/openai/math/blob/main/preprints/The-logarithmic-Brunn-Minkowski-conjecture-September-23-2026/paper.pdf}%
		{\emph{The logarithmic Brunn--Minkowski conjecture}}},
	preprint, \mbox{September~23, 2026}.
	
	\bibitem{PayneWeinberger}
	L.E.~Payne, H.F.~Weinberger,
	\emph{An optimal Poincar\'e inequality for convex domains},
	Arch. Rational Mech. Anal. \textbf{5} (1960), 286--292.
	
	\bibitem{Postnikov}
	A.~Postnikov,
	\emph{Permutohedra, associahedra, and beyond},
	Int. Math. Res. Not. (2009), no.~6, 1026--1106.
	
	\bibitem{Putterman}
	E.~Putterman,
	\emph{Equivalence of the local and global versions of the $L^p$-Brunn--Minkowski inequality},
	J. Funct. Anal. \textbf{280} (2021), Paper No.~108956.
	
	\bibitem{Reilly}
	R.C.~Reilly,
	\emph{Applications of the Hessian operator in a Riemannian
		manifold},
	Indiana Univ. Math. J. \textbf{26} (1977), 459--472.
	
	\bibitem{RotemComplex}
	L.~Rotem,
	\emph{A letter: The log-Brunn--Minkowski inequality for complex bodies},
	(2014),
	\mbox{arXiv:1412.5321}.
	
	\bibitem{Saroglou}
	C.~Saroglou,
	\emph{Remarks on the conjectured log-Brunn--Minkowski inequality},
	Geom. Dedicata \textbf{177} (2015), 353--365.
	
	\bibitem{Schneider}
	R.~Schneider,
	\emph{Convex Bodies: The Brunn--Minkowski Theory},
	2nd expanded edition, Encyclopedia of Mathematics and its Applications,
	vol.~151, Cambridge University Press, Cambridge, 2014.
	
	\bibitem{ShanGroup}
	J.~Shan,
	\emph{The $L_p$ dual Minkowski problem for group-invariant
		convex bodies},
	Adv. Math. \textbf{498} (2026), Paper No.~111038.
	
	\bibitem{ShanDual}
	J.~Shan,
	\emph{The dual Minkowski problem under group actions},
	Adv. Math. \textbf{505} (2026), Paper No.~111306.
	
	\bibitem{ShanDiscrete}
	J.~Shan,
	\emph{The discrete $L_p$ Minkowski problem for negative $p$},
	(2026),
	\mbox{arXiv:2609.01429}.
	
	\bibitem{VanHandel}
	R.~van Handel,
	\emph{The local logarithmic Brunn--Minkowski inequality for zonoids},
	in \emph{Geometric Aspects of Functional Analysis:
		Israel Seminar (GAFA) 2020--2022}
	(R.~Eldan, B.~Klartag, A.~Litvak, E.~Milman, eds.),
	Lecture Notes in Math., vol.~2327,
	Springer, Cham, 2023, pp.~355--379.
	
	\bibitem{ZhuCentroAffine}
	G.~Zhu,
	\emph{The centro-affine Minkowski problem for polytopes},
	J. Differential Geom. \textbf{101} (2015), 159--174.
	
	
	\bibitem{ZhuNegative}
	G.~Zhu,
	\emph{The $L_p$ Minkowski problem for polytopes for $p<0$},
	Indiana Univ. Math. J. \textbf{66} (2017), 1333--1350.
	
\end{thebibliography}
\end{document}